\documentclass[A4paper]{article}

\usepackage{lipsum}        

\usepackage{bbm}

\usepackage{xargs}                      
\usepackage[pdftex,dvipsnames]{xcolor}  
\usepackage{enumitem}
\makeatletter
\newcommand{\mylabel}[2]{#2\def\@currentlabel{#2}\label{#1}}
\makeatother
\usepackage[colorinlistoftodos,prependcaption,textsize=tiny]{todonotes}
\newcommandx{\unsure}[2][1=]{\todo[linecolor=red,backgroundcolor=red!25,bordercolor=red,#1]{#2}}
\newcommandx{\change}[2][1=]{\todo[linecolor=blue,backgroundcolor=blue!25,bordercolor=blue,#1]{#2}}
\newcommandx{\info}[2][1=]{\todo[linecolor=OliveGreen,backgroundcolor=OliveGreen!25,bordercolor=OliveGreen,#1]{#2}}
\newcommandx{\improvement}[2][1=]{\todo[linecolor=Plum,backgroundcolor=Plum!25,bordercolor=Plum,#1]{#2}}
\newcommandx{\thiswillnotshow}[2][1=]{\todo[disable,#1]{#2}}
\newcommandx{\SD}[2][1=]{\todo[linecolor=yellow,backgroundcolor=yellow!25,bordercolor=yellow,#1]{#2}}
\usepackage{titlesec}

\titleformat{\paragraph}
{\normalfont\normalsize\bfseries}{\theparagraph}{1em}{}
\titlespacing*{\paragraph}
{0pt}{3.25ex plus 1ex minus .2ex}{1.5ex plus .2ex}

\usepackage[a4paper,top=3cm,bottom=2cm,left=3cm,right=3cm,marginparwidth=1.75cm]{geometry}
\usepackage[utf8]{inputenc}
\usepackage{authblk}
\usepackage{amsmath}
\usepackage{mathtools}
\usepackage{cases}
\usepackage{bm}
\usepackage{amsfonts}
\usepackage{subfiles}
\usepackage{multicol}
\usepackage{tabularx}
\usepackage{subcaption}
\usepackage{tikz}
\usepackage{caption}
\usepackage[absolute,overlay]{textpos}
\usepackage{ifthen}
\usepackage{tcolorbox}
\usepackage{mathrsfs}
\usepackage{scalerel}
\usepackage{graphics}

\tcbuselibrary{theorems}
\tcbuselibrary{skins}

\usepackage{algorithm}
\usepackage{algpseudocode}

\usepackage{mycommands}
\usepackage{xcolor}

\newcommand\righttwoarrow{%
        \mathrel{\vcenter{\mathsurround0pt
                \ialign{##\crcr
                        \noalign{\nointerlineskip}$\rightarrow$\crcr
                        \noalign{\nointerlineskip}$\rightarrow$\crcr
                }%
        }}%
}

\usepackage{amsthm,amssymb}
\newtheorem{theorem}{Theorem}[section]

\newtheorem{lemma}[theorem]{Lemma}

\newtheorem{prop}[theorem]{Proposition}
\newtheorem{ex}{Example}
\newtheorem{assum}{Assumption}

\newtheorem{remark}{Remark}
\theoremstyle{definition}
\newtheorem{definition}{Definition}[section]

\usepackage[toc,page]{appendix} 
\usepackage{hyperref}
\hypersetup{
     colorlinks   = true,
     linkcolor    = blue,
     citecolor    = red
}
\usepackage{soul}

\title{Efficient Bregman Proximal Calculus and its Applications}
\author[*]{Shida Wang}
\author[**]{Jalal Fadili}
\author[*]{Peter Ochs}
\affil[*]{Department of Mathematics, Saarland University, Germany}
\affil[**]{Normandie Universit\'e, ENSICAEN, UNICAEN, CNRS, GREYC, France.}
\date{\today}

\begin{document}
\maketitle
\begin{abstract}
In this paper, we propose a novel Bregman proximal gradient method with a variable Breg-
man divergence. The main bottleneck is evaluating the Bregman proximal mapping.
For this, we start by developing a Bregman proximal calculus which enables us to efficiently
evaluate the Bregman proximal mapping under low-rank perturbations. To demonstrate the
\textcolor{black}{design} of this method, we consider two types of Bregman divergence: one that incorpo-
rates linear inequality constraints and another that uses a variable metric inspired by the 0SR1
scheme. Moreover, we prove the convergence of the inexact version of our algorithms under
tractable criteria. The performance of our algorithms is demonstrated on several numerical
experiments including an unbalanced optimal transport problem and the Poisson linear inverse
problem.
\end{abstract}
\section{Introduction}
Convex composite optimization appears in machine learning, image processing and inverse problems. In many of these applications, the objective function consists of a differentiable term and a nonsmooth regularizer, sometimes with constraints. To address this kind of problems, it is common to use forward backward splitting methods (FBS). 

A FBS method combines a gradient step for the differentiable part, followed by a proximal mapping for the nonsmooth part. The standard convergence analysis relies on Lipschitz continuity of the gradient. However, this assumption does not hold for several models including the Poisson inverse problem. Therefore, relative smoothness is introduced \cite{bauschke2017descent,lu2018relatively}. It leads to the \textcolor{black}{design} of Bregman proximal gradient methods, which replace the quadratic term in the proximal subproblem of FBS by a Bregman divergence and allow Lipschitz continuity to be replaced by relative smoothness. The Bregman divergence relies on the choice of a kernel, which can also account for the geometry of the feasible set or the local geometry of the smooth term. However, this advantage comes with a computational difficulty, leading to an untractable subproblem. 

In this paper, we develop a Bregman proximal calculus for Bregman proximal mappings whose kernels are perturbed by a function composed with a linear operator. The resulting formula allows us to evaluate the perturbed proximal mapping through a simpler Bregman proximal mapping and a root-finding problem. When the perturbation effects in a low dimensional space, the root-finding problem has small dimension. We apply this calculus to two constructions: entropy kernels for linear inequality constraints, and variable kernels incorporating limited memory quasi-Newton curvature. In both cases, we account for errors in the solution of the corresponding root-finding problem.

To be more precise, we consider this problem in a Euclidean space $\R^n$:
\begin{equation}\label{eq:general}
    \min_{x\in\mathcal{C}\subset \R^n} \Phi(x)\,,\quad\Phi(x)= g(x) + f(x)\,,
\end{equation}
where $\mathcal{C}$ is a nonempty closed convex subset of $\R^n$, $\map{g}{\R^n}{\R\cup\set{+\infty}}$ is a proper, convex, lower semi-continuous function and $f$ is a convex continuously differentiable function on $\sint \dom f\neq \emptyset$(see below for a precise description). Additionally, we assume that $f$ is  $L$-relatively smooth with respect to a Legendre function $\map{h}{\R^n}{\R\cup\set{+\infty}}$ which is a generalization of the $L$-smoothness property \cite{bauschke2017descent,lu2018relatively} (see See Section 3.2 for all definitions).

To tackle the problem \eqref{eq:general}, the FBS takes the form, i.e.,  
\begin{equation}\label{eq:fbs}
    x_\kp =\argmin_{x\in C \subset \R^n } g(x) + \scal{\nabla f(x_k)}{x-x_k} + \frac{1}{\tau}\norm[]{x-x_k}^2\,,\quad\text{for $\tau>0$.}
\end{equation}
with the stepsize chosen to guarantee the convergence \cite{bauschke2017correction}. For a Legendre kernel $h$, the corresponding Bregman divergence is  
\begin{equation*}
    D_h(x,y)\coloneqq h(x) - h(y)-\scal{\nabla h(y)}{x-y}\,.
\end{equation*}
Replacing the quadratic term in \eqref{eq:fbs} by this divergence yields the Bregman proximal gradient (BPG)  \cite{beck2017first}.
\begin{equation}\label{update:bregman}
    x_\kp \in\argmin_{x\in C\subset\R^n} g(x) + \scal{\nabla f(x_k)}{x-x_k} + \frac{1}{\tau}D_h(x,x_k)\,,\quad \text{for $\tau>0$.}
\end{equation}
The relevant smoothness condition is the convexity of $Lh-f$ on $\sint\dom h$, for some $L>0$, which yields a descent inequality in terms of $D_h$ and recovers the usual smoothness condition when $h(x)=\norm[]{x}^2$ \cite{bauschke2017descent,lu2018relatively}.
Beside the generalization of Lipschitz continuity, BPG proves to be useful when specific Kernels are chosen. For example, the negative entropy $h(x)=\sum_{i=1}^nx_i\log x_i$ gives a closed form of the proximal mapping when $g$ is the indicator of a probability simplex. However, if there are more linear constraints, the BPG update may not have a simple computation. Likewise, changing the kernel to incorporate curvature information generally makes many BPG mappings untractable.
We address these difficulties by kernels of the form
$\tilde h = h+ \mathrm{s}\rho\circ A,\qquad \mathrm{s}\in\set{+1,-1},\qquad A\colon \R^n\to\R^m$. 
under some assumptions which ensures that the perturbed kernel remains Legendre and the corresponding proximal mapping is well defined. In particular, for constraints $Ax\geq b$, we use the positive perturbation with $\rho(y)=\sum_{j=1}^m(y_j-b_j)\log(y_j-b_j)$. Thus, the domain of the kernel incorporates the inequality constraints. For the variable kernel, we  consider $h_k(x)=h_0(x)+\frac{1}{2}\langle x,M_kx\rangle$ where $h_0$ is a simple kernel and $M_k$ is a positive definite matrix with a low-rank perturbation. This structure allows limited-memory quasi-Newton information to enter the BPG step with a tractable evaluation through the proposed Bregman proximal calculus.  

\textbf{Main contributions:}
Our main contributions can be summarized as follows:
\begin{enumerate}
    \item We establish a Bregman Proximal Calculus for kernels of the form $h+\mathrm{s}\rho\circ A$. Using duality, we reduce the perturbed proximal mapping to the evaluation of a mapping with respect to $h$ and a root-finding problem which can be solved by a semi-smooth Newton method.
    \item We apply this calculus to convex composite problems with linear inequality constraints. The resulting inexact BPG method uses a perturbed negative entropy kernel. We also give three computable stopping criteria for the solution of the root-finding problem to guarantee feasibility and to control approximation errors.
    \item We develop an inexact variable BPG method with backtracking and instantiate its kernels using the zero-memory symmetric rank one (0SR1) scheme. Two computable stopping criteria control the errors of solving the corresponding root-finding problems. 
\end{enumerate}
\section{Related Work}

\textbf{Bregman proximal gradient algorithm.}
A broad class of FBS algorithms to solve \eqref{eq:general} requires Lipschitz continuity of the gradient of $f$ to guarantee convergence. This property is crucial to derive a descent lemma \cite{bertsekas1997nonlinear}. BPG is derived from the so-called mirror descent algorithm introduced by 
Nemirovsky and Yudin \cite{nemirovskij1983problem} and the proximal method with D-function by \cite{censor1992proximal,chen1993convergence}, which, from a view of operator splitting,  can be regarded as a warped proximal iterations \cite{bui2020warped}.  It was further developed in \cite{ auslender2006interior, beck2003mirror,Bolte2017,mukkamala2020convex}. Recently, a stochastic Bregman primal-dual Hybrid splitting algorithm was developed in \cite{silveti2021stochastic}. The mirror descent algorithm required the boundedness of $\nabla f$ to guarantee its convergence \cite{beck2017first} before the concept of relative smoothness was introduced. In addition, many practical problems modeled by \eqref{eq:general}, such as Poisson inverse problems \cite{bertero2009image} do not have the Lipschitz continuity nor the boundedness of $\nabla f$. Thus, \cite{bauschke2017descent,lu2018relatively} introduced the relative smoothness of $f$ with respect to some kernel function $h$, which yields a descent lemma with respect to $f$ of \eqref{eq:general} involving the Bregman divergence $D_h$. These authors proved an $O(1/k)$ convergence rate for the objective, which turns out to be optimal for the class of relative smooth functions \cite{dragomir2022optimal}.

\textbf{Proximal quasi-Newton method.} Another drawback of BPG is that the fixed stepsize may be small in practice, leading to slow convergence. This can be improved by combining a backtracking strategy, a Bregman divergence and Newton metrics. In \cite{doikov2023gradient}, they proposed a regularization of the Newton method with Bregman distances, namely a composite metric of a Newton metric and a scaled Bregman distance. However, the evaluation of a proximal mapping with this composite metric is even more difficult and the convergence guarantee requires strong assumptions such as the Lipschitz continuity of the Hessian $\nabla^2 f$ in \eqref{eq:general}. In order to utilize the local geometry of $f$ as well as the advantages of Bregman divergence, we propose another algorithm: a Bregman quasi-Newton method with a quasi-Newton metric generated by 0SR1 method. The main difficulty lies in the evaluation of a low-rank perturbed Bregman proximal mapping. Inspired by \cite{becker2019quasi,wang2025quasi}, we develop a Bregman proximal calculus to address this issue. The evaluation of the low-rank perturbed Bregman proximal mapping can be decomposed into two tasks: a root-finding problem and a simple Bregman proximal mapping. We also consider the case where the root-finding problem may not be solved exactly. To tackle this, we also provide three tractable criteria to ensure the convergence of our algorithm when the low dimensional subproblem is solved inexactly.

\section{Preliminaries}
\textbf{Notation and background}.
Let $\R^n$ and $\map{\norm[]{\cdot}}{\R^n}{\R}$ be the Euclidean norm on $\R^n$. We use the notation $\overline \R\coloneqq \R\cup\{\pm\infty\}$ for the extended real line. A function $\map{f}{\R^n}{\overline \R}$ is coercive if $\lim_{\norm[]{x}\to +\infty}f(x)=+\infty$ and {is super-coercive if $\lim_{\norm[]{x}\to+\infty}\frac{f(x)}{\norm[]{x}}=+\infty$}. $\Gamma_0(\R^n)$ denotes the class of all convex, lower semi-continuous (abbreviated as lsc) functions $\map{f}{\R^n}{\overline \R}$ such that $\dom f = \set{x\in \R^n \vert f(x)<+\infty}\neq \emptyset$ (i.e. proper). $\mathrm{bdry}\ \dom f$ denotes the boundary of $\dom f$ and $\ri\dom f$ denotes the relative interior of $\dom f$.  Given $f\in \Gamma_0(\R^n)$, the set of global minimizers of $f$ is denoted by $\argmin f$. $\R_+^n$ refers to the set $\set{x\in\R^n\vert x_i\geq 0,\text{for $i=1,2,\ldots n$}}$ and $\R_{++}^n$ refers to the open orthant $\set{x\in\R^n\vert x_i> 0,\text{for $i=1,2,\ldots n$}}$. We denote by $\ell_+^1(\N)$ the set of all summable sequences in $\R_+$. $\mathcal{S}_{++}(\R^n)\subset \R^{n\times n}$ denotes the set of symmetric positive definite matrices and $\mathcal{S}_{0}(\R^n)\subset \R^{n\times n}$ denotes the set of symmetric positive semidefinite matrices. Given a set $C\subset \R^n$, $i_{C}$ is the indicator function of the set $C$.
\subsection{Set-valued mappings}
We define a set-valued operator $A\colon{\R^n}\righttwoarrow{{\R^n}}$ by its graph
\begin{equation*}
    \Graph \mathcal{A} \coloneqq \{(x,y)\in \R^n\times \R^n|x\in \mathrm{Dom}(\mathcal{A}), y\in \mathcal{A}x\}\,.
\end{equation*}
Here, the domain of $A$ is given by
\begin{equation*}
    \dom\mathcal{A}\coloneqq\{ x\in \R^n|\mathcal{A}x \neq \emptyset\},
\end{equation*}
and the range of $\mathcal{A}$ is given by 
\begin{equation*}
    \mathrm{ran}\,A\coloneqq \bigcup_{x\in \R^n}\mathcal{A}x\,.
\end{equation*}
Given two set-valued operators $\mathcal{A},\mathcal{B}\colon {\R^n}\righttwoarrow{\R^n}$, we define $\mathcal{A}+\mathcal{B}\colon \R^n\righttwoarrow{\R^n}$ as follows:
\[
\begin{split}
    \dom \mathcal{A}+\mathcal{B} &= \dom \mathcal{A}\cap \dom\mathcal{B}\,,\\
    (\mathcal{A}+\mathcal{B})x &= \mathcal{A}x + \mathcal{B}x\coloneqq \{y\in \R^n\vert \exists y_1\in \mathcal{A}x,\exists y_2\in \mathcal{B}x\,\  \mathrm{such\ that}\,\ y=y_1+y_2 \}\,.\\
\end{split}
\]
The inverse of $\mathcal{A}$ is denoted by $\mathcal{A}^{-1}$ and is given by $\mathcal{A}^{-1}(y)\coloneqq\{x\in \R^n\vert y\in \mathcal{A}x\}$. 
For a proper, lower semi-continuous, convex function $f$, the subdifferential of $f$ is $\partial f$ which is a set-valued mapping. Here, we adopt the common definition of the subdifferential $\partial f$ \cite[Definition 16.1]{bauschke2017correction}. If $\partial f(x)\neq\emptyset$, we say $f$ is subdifferentiable at $x$. The domain of the subdifferential is $\dom \partial f=\set{x\in X\vert \partial f(x)\neq \emptyset}$.

\subsection{Differential calculus and convex analysis}
First, we need some preliminaries from \cite{rockafellar2015convex}.
\begin{definition}
Let $\map{f}{\R^n}{\overline{\R}}$ be a proper function. The (Legendre-Fenchel) conjugate function of $f$ is $\map{f^*}{\R^n}{\overline{\R}}$ and is  defined by
\begin{equation}
    f^*(v)\coloneqq \sup_{x\in \R^n}\{\scal{v}{x}-f(x)\}\,.
\end{equation}
\begin{theorem}[\cite{rockafellar2015convex}, Theorem 25.5]\label{thm:continuityofgradient}
Let $f$ be a proper convex function on $\mathbb{R}^n$, and let $D$ be
the set of points where $f$ is differentiable. Then $D$ is a dense subset of
$\operatorname{int}(\operatorname{dom} f)$, and its complement in
$\operatorname{int}(\operatorname{dom} f)$ is a set of measure zero.
Furthermore, the gradient mapping
\[
\nabla f : x \mapsto \nabla f(x)
\]
is continuous on $D$.
\end{theorem}
\end{definition}
In the following theorem, we have combined \cite[Corollary 31.2.1]{rockafellar2015convex} and \cite[Theorem 31.3]{rockafellar2015convex}.
\begin{theorem}[Fenchel's duality theorem]\label{Thm:FenchelDuality}
Let $f\in\Gamma_0(\R^n)$,  $g\in\Gamma_0(\R^m)$, and $A\in\R^{m\times n}$. One has 
\[ \inf_{x\in\R^n} f(x)+g(Ax)=\sup_{y\in\R^m}-g^*(-y)-f^*(A^\top y)\,,\]
and the supremum is attained at some $y^*$ if  there exists an $x\in\ri (\dom f)$ such that $Ax\in\ri(\dom g)$. Furthermore, in order that $x^*$ and $y^*$ be vectors such that 
\begin{multline}
    f(x^*)+g(Ax^*)=\inf_{x\in\R^n} (f(x)+g(Ax))\\=\sup_{y\in\R^m}(-g^*(-y)-f^*(A^\top y))=-g^*(-y^*)-f^*(A^\top y^*)\,,
\end{multline}
it is necessary and sufficient that $x^*$ and $y^*$ satisfy the Kuhn-Tucker conditions:
\[
A^\top y^*\in\partial f(x^*),\quad Ax^*\in\partial g^*(-y^*)\,.
\]

\end{theorem}
\begin{theorem}[Toland–Singer's duality theorem \cite{singer2006duality}]
   Let $f$ and $g$ be in $\Gamma_0(\R^n)$. We have 
   \[
   \inf_{x\in\dom f} (f(x) -g(x))=\inf_{y\in\R^n}(g^*(y)-f^*( y))\,.
   \]
\end{theorem}
\begin{definition}[Legendre function]
Suppose $h\in\Gamma_0(\R^n)$. We say that $h$ is:
    \begin{enumerate}
        \item essentially smooth, if $h$ is differentiable on $\sint\dom h \neq \emptyset$, and $\norm[]{\nabla h(x_n)} \to \infty$ whenever $x_n\to x\in \mathrm{bdry}\ \dom h$; 
        
        \item essentially strictly convex, if $h$ is strictly convex on every convex subset of $\dom\partial h$;
        \item Legendre, if it is both essentially smooth and essentially strictly convex.
    \end{enumerate}
\end{definition}
We denote by $\mathrm{Leg}\,(\R^n)$ the class of Legendre functions $\map{h}{\R^n}{\overline \R}$.
\textcolor{black}{
\begin{theorem}[\cite{Bauschke}]\label{thm:e-s interior}
The following are equivalent:
\begin{enumerate}
\item  $f$ is essentially smooth.
\item $\sint \dom f\neq \emptyset$ and $\partial f $ is single-valued on its domain.
\item $ \dom\partial f=\sint\dom f\neq \emptyset$ and $\partial f$ is single-valued on its domain.
\end{enumerate}
\end{theorem}
}
\textcolor{black}{
\begin{theorem}[Duality \cite{Bauschke}] \label{thm 5.4:bauschke}
  $f$  is essentially smooth if and only if $f^*$ is essentially strictly convex.
\end{theorem}
}
\begin{prop}[\cite{Bauschke}]\label{prop:domPartialh=intdomh}
Let $h\in\Leg(\R^n)$. Then,  
    \begin{enumerate}
        \item  $h^*$ is Legendre.
        \item $\dom\nabla h=\sint\dom h\neq \emptyset$.
        \item $h$ is strictly convex on $\sint\dom h$.
    \end{enumerate}
\end{prop}
\begin{theorem}Let $h\in\Leg (\R^n)$.
    \begin{equation*}
        \map{\nabla h}{\sint\dom h}{\sint\dom h^*}
    \end{equation*}
is bijective, with inverse $\map{(\nabla h)^{-1}=\nabla h^*}{\sint \dom h^*}{\sint \dom h}$.
\end{theorem}
\begin{definition}(Bregman divergence)
Let $h\in\Leg(\R^n)$. The Bregman divergence corresponding to $h$ is defined by 
    \begin{equation}
        \map{D_{h}}{\R^n\times \sint\dom h}{[0,+\infty]}\,,\quad (x,y)\mapsto h(x)-h(y) - \scal{\nabla h(y)}{x-y}\,,
    \end{equation}
    and we have, for any $y\in\sint\dom h$,  $\dom\nabla D_{h}(\cdot,y)=\dom \nabla h$.
\end{definition}
\begin{definition}
Let $h\in\Leg(\R^n)$ with $\sint\dom h \neq \emptyset$.
\begin{equation*} 
    \mathcal{F}(h) \coloneqq\set{ F\in\textcolor{black}{\Gamma_0(\R^n)}\,\vert\, \text{$F$ is differentiable on $\sint\dom F \supseteq \sint \dom h$.}}\,.
\end{equation*}
If $F_1$ and $F_2$ are in $\mathcal{F}(h)$, then 
\begin{equation*}
    F_1\succeq F_2\iff (\forall x \in \dom h)(\forall y \in \sint \dom h)\quad D_{F_1}(x,y)\textcolor{black}{\geq} D_{F_2}(x,y)\,.
\end{equation*}
For every $\alpha\in(0,+\infty)$,
\begin{equation*}
    \mathcal{P}_\alpha(h)\coloneqq\set{F\in\mathcal{F}(h)\vert F\succeq\alpha h}.
\end{equation*}
\end{definition}


\begin{theorem}[Properties of Bregman divergence \cite{bauschke2018regularizing}]
Let $x\in \R^n$ and $h\in\Leg(\R^n)$ with $\sint \dom h\neq \emptyset$. Let $y\in \sint\dom h$. Then:
    \begin{enumerate}
        \item $D_h(\cdot,y)$ is convex, lower semicontinuous, and proper with $\dom D_h(\cdot,y)=\dom h$.
        \item $D_h(\cdot,y)$ is coercive.
        \item $D_h(x,y)=0\iff x=y$.
    \end{enumerate}
\end{theorem}
\begin{definition}[Relative smoothness \cite{bauschke2017descent}]
    Suppose $h$ is a Legendre function and $\map{f}{\R^n}{\R}$ is a proper and lower semicontinuous function with $\dom h\subset \dom f$ which is continuously differentiable on $\sint\dom h$.
    $f$ is called relatively smooth if there exists $L>0$ such that $Lh-f$ is convex on $\sint\dom h$. 
\end{definition}
We will need a very useful identity from \cite{chen1993convergence}. 
\begin{lemma}[Three point identity]\label{Lemma:three points}
    Let $h\in\Leg(\R^n)$. For any $(x,y,z)\in\dom h\times\sint\dom h\times\sint \dom h$, the following identity holds:
    \begin{equation}
        D_h(x,z) - D_h(x,y) - D_h(y,z) = \scal{\nabla h(y)-\nabla h (z) }{x-y}\,.
    \end{equation}
\end{lemma}



\section{Bregman Proximal Calculus}\label{section:Bregman Calculus}
Many Bregman divergences adopted by previous works are either in simple form or used in abstract discussion while little attention is paid to computational aspects. Therefore, it is of high interest to develop a new series of more computationally tractable Bregman divergences. We provide a Bregman proximal calculus which explores the first step in broadening the use of Bregman divergence by allowing for the composition of a simple kernel function (e.g. Burg's entropy) and a perturbation involving a linear transformation.  Our Bregman proximal calculus splits the evaluation into two tasks. One is a low dimensional root-finding subproblem and the other is an evaluation of the proximal mapping with a simple Bregman divergence.

We first consider the following minimization problem on $\R^n$ for a given $\bar x \in \sint \dom h$ satisfying $A\bar x\in\sint\dom \rho$ and $c\in \R^n$:
\begin{equation}\label{eq:bregman-min}
    T_g(\bar x) \colon{\R^n}\righttwoarrow{{\R^n}},\, \bar x\mapsto \argmin_{x\in \R^n} \scal c x + g(x) + D_{\tilde h}(x,\bar x)\,,
\end{equation}
where $\tilde h = h+\mathrm{s}\rho \circ A$ with $\mathrm{s}\in\{1,-1\}$, and $\map{A}{\R^n}{\mathcal \R^m}$ is a bounded linear operator.
We suppose that the following holds:
\begin{assum}\label{assum:update-step}
We assume:
\begin{enumerate}[label=(\roman*)]
    \item\label{assum1:interior} $\dom g\cap \sint\dom h \cap\sint\dom\rho\circ A\neq \emptyset$.
    \item\label{assum1:convexity+leg} $g\in\Gamma_0(\R^n)$, $h\in\mathrm{Leg}(\R^n)$, $\rho\in\mathrm{Leg}(\mathcal \R^m)$.
    \item\label{assum:leg} $\tilde h$ is a Legendre function.
    \item\label{assum:supercoercive} $g+\tilde h$ is supercoercive.
    \item\label{assum:surjective} $\mathrm{ran}\ A = \R^m$.
\end{enumerate}
\end{assum}
\begin{remark}
\textcolor{black}{
\ref{assum1:interior} guanrantees the existence of feasible solutions of the \eqref{eq:general} and \ref{assum:supercoercive} guarantees the existences of the solution to \eqref{eq:bregman-min}. \ref{assum1:convexity+leg} assumes all kernels are Legendre functions. In fact, when $s=1$, \ref{assum:leg} in Assumption~\ref{assum:update-step} is redundant due to the closedness of the Legendre class under the sum and composition with a linear operator.  \ref{assum:surjective} assumes that $A$ is surjective.}
\end{remark}
If $\mathrm{s}=-1$, we additionally require  Assumption~\ref{assum:update-step}\ref{assum:leg} to guarantee $\tilde h$ is still a Legendre function.

\textcolor{black}{Though the perturbed Bregman divergence we considered is complicated, we will show later that the evaluation of the corresponding mapping can be decomposed into a simple Bregman mapping and a tractable root-finding problem. However, when $\mathrm{s}=-1$, the following additonal assumption is also needed to guarantee the existence and monotonicity of the root-finding problem. }
\begin{assum}\label{assum:update-s-minus1}
 $\gamma \mapsto \rho^*(\gamma) - (g+h)^*(\eta + A^\top\gamma)$
is strictly convex for any \(\eta \in \mathbb{R}^n\).
\end{assum}

Here, $T_g(\bar x)$ is in fact single-valued under \eqref{assum:update-step}. The problem in \eqref{eq:bregman-min} is often referred to as a Bregman proximal mapping. Compared to the standard situation, we account for a perturbation $\mathrm{s}\rho\circ A$ of $h$, usually making the problem intractable. However, the ability of the perturbation to adapt to the geometry motivates its usage as a generalized metric similar to quasi-Newton methods in the Euclidean case, and there is a need for an efficient solution. 
We have the following simple example satisfying Assumptions~\ref{assum:update-step} and~\ref{assum:update-s-minus1}. 
\begin{ex}\label{example:hplusV}
Consider $h_0\in\Leg(\R^n)$. Let $\tilde h(x)=h_0(x)+\frac{1}{2}\norm[V]{x}^2$ where $V=r\opid +\mathrm{s}Q\in\mathcal{S}_{++}(\R^n)$ with $r>0$, $\opid$ being the identity and $Q=UU^T\in\mathcal{S}_0(\R^n)$ for some $U\in\R^{n\times r}$. Here, $\mathrm{s}\in\set{1,-1}$. Then $\tilde h$ defined by $h(x)\coloneqq h_0(x)+\frac{1}{2}\norm[]{x}^2$ and $\tilde\rho\coloneqq\frac{1}{2}\norm[]{U^\top x}^2$ satisfies Assumption~\ref{assum:update-step} and~\ref{assum:update-s-minus1}. A broad class of metrics generated by quasi-Newton methods can be represented as a low-rank perturbed metric $V$ (see \cite{becker2019quasi,kanzow2022efficient}).
\end{ex}
The well-posedness of the update \eqref{eq:bregman-min} is given by the following results.

\begin{lemma}\label{lemma:well-possedness} Let Assumption \ref{assum:update-step} hold. Then the solution mapping $T$ is a non-empty and single-valued mapping from $ \sint\dom \tilde h$ to $\sint \dom \tilde h$.
\end{lemma}
\begin{proof}
This proof follows from combining Proposition 3.23 (v)(b), 3.22 (ii)(c), 3.22 (ii)(d), 3.21 (vii), and 3.5 (ii) in \cite{bauschke2003Bregman}.
\end{proof}
The task of finding the minimizer of \eqref{eq:bregman-min}, which is denoted by $x^+$, boils down to computing a `simple' Bregman proximal mapping and solving a root-finding problem.
\begin{theorem}\label{thm:Bregman proximal calculus}
Let Assumptions \ref{assum:update-step} and \ref{assum:update-s-minus1} hold. Let $\bar x\in   \sint \dom \tilde h$.  Then $x^+$ is the unique minimizer of \eqref{eq:bregman-min} if and only if
    \begin{equation}\label{eq:simpleevaluation-banach}
         x^+= (\partial g+\nabla h)^{-1}(\nabla h(\bar x) -c -\mathrm{s} A^\top \beta^+)\,,\\
    \end{equation}
    where $\beta^+$ is the unique solution of $\ell(\beta)=0$, and the mapping $\ell$ is defined as follows:
    \begin{equation}\label{eq:root-finding}
        \ell(\beta) \coloneqq - A(\partial g+\nabla h)^{-1}(\nabla h(\bar x) - c -\mathrm{s} A^\top \beta)  + \nabla \rho^*(\beta+\nabla \rho (A\bar x ))\,,
    \end{equation}
   which is a strictly monotone mapping from $\dom \ell\subset\R^m$ to $\R^m$.
\end{theorem}

\begin{proof}
The primal problem \eqref{eq:bregman-min}  can be written up to an additive constant as 
\begin{equation}\label{eq:Bregman-min2}
        \min_{x\in\R^n} g(x) + \scal{c}{x} + h(x)-h(\bar x)-\scal{\nabla h(\bar x)}{x} + \mathrm{s} (\tilde\rho(x)-\tilde\rho(\bar x)-\scal{\nabla \tilde\rho(\bar x)}{x})\,,
    \end{equation}
where $\tilde\rho(x)=\rho(Ax)$ for any $x\in \R^n$. By Lemma~\ref{lemma:well-possedness}, Problem \eqref{eq:Bregman-min2} has a unique solution $x^+$,   which belongs to $\dom g\cap \sint\dom\tilde h$. Since $h\in\Leg(\R^n)$ and $g$ is convex by Assumption~\ref{assum:update-step}\ref{assum1:interior} and~\ref{assum1:convexity+leg}, $g+h$ is essentially strictly convex.  It yields that $(g+h)^*$ is essentially smooth \textcolor{black} {due to Theorem \ref{thm 5.4:bauschke}}. Moreover, $\partial(g+h)^{-1}=\partial (g+h)^*$ is single-valued on \textcolor{black}{$\sint \dom (g+h)^*$}.  Since $\rho\in\Leg(\R^m)$  by Assumption~\ref{assum:update-step}\ref{assum1:convexity+leg}, $\rho^*$ is differentiable in $\sint \dom\rho^*$. \textcolor{black}{By Theorem \ref{thm:e-s interior}, we have $\dom \partial (g+h)^* =\sint \dom  (g+h)^* $ and  $ \dom \partial \rho^* =\sint \dom  \rho^*$. Thus, for any $x\in \dom \partial\rho^*$ ($x\in \partial \dom (g+h)^*$ ), we have $\partial \rho^*(x)=\{\nabla \rho^*(x)\}$ ($ \partial (g+h)^*(x)=\set{\nabla (g+h)^*}$, respectively) is single-valued.} 

For convenience, we set 
\[
\begin{split}
    P(x)&=g(x)+\scal{c}{x}+h(x)-h(\bar x)-\scal{\nabla h(\bar x)}{x}\,,\\
    Q(y)&=\rho(y)-\rho(A\bar x)-\scal{\nabla \rho(A\bar x)}{y}\,,\\
\end{split}
\]
where $x\in\R^n$ and $y\in\R^m$. 
First, we consider the case when $s=1$. Then \eqref{eq:Bregman-min2} can be rewritten as 
\begin{equation}\label{eq:P+Q}
\min_{x\in\R^n} P(x)+Q(Ax)\,.
\end{equation}
 By Assumption~\ref{assum:update-step}\ref{assum1:interior}, there exists $x_0\in\ri \dom P$ such that $Ax_0\in\ri\dom Q$ and hence Fenchel's duality Theorem~\ref
{Thm:FenchelDuality} applies. The dual problem of \eqref{eq:Bregman-min2} is
\begin{equation}\label{eq:duals=1}
    \sup_{y\in\R^m}-P^*(A^\top y)-Q^*(-y)\,.
\end{equation}
Let $\beta = -y$. By the definition of $P$ and $Q$, \eqref{eq:duals=1} is equivalent to
\begin{equation}\label{eq:duals=1beta}
    \inf_{\beta\in\R^m}(g+h)^*(\nabla h(\bar x)-c-A^\top \beta)+\rho^*(\beta+\nabla \rho(A\bar x))\,.
\end{equation}
The existence of the solution $\beta^*$ to \eqref{eq:duals=1beta} and $-A^\top\beta^*\in\partial (g+h)(x^*)+c-\nabla h(\bar x)$ are guaranteed by Theorem~\ref{Thm:FenchelDuality}. \textcolor{black}{Thus, $\nabla h(\bar x)-A^\top\beta^*-c\in\dom \partial (g+h)^*= \sint\dom  (g+h)^*$.}  Using Fermat's rule, by the differentiability of $(g+h)^*$ on $\sint \dom (g+h)^*$ and $\rho^*$, the optimality condition of \eqref{eq:duals=1beta} is $\ell(\beta)=0$  where 
\[
\ell(\beta) \coloneqq -A\textcolor{black}{\nabla (g+h)^*}(\nabla h(\bar x)-c-A^\top \beta)+\nabla \rho^*(\beta+\nabla \rho(A\bar x))\,.
\]
Since $\rho$ is Legendre, $\rho^*$ is Legendre and therefore strictly convex on $\sint\dom\rho^*$. Thus
$\rho^*(\beta+\nabla \rho(A\bar x))$ is strictly convex, while
$(g+h)^*(\nabla h(\bar x)-c-A^\top \beta)$ is convex. Therefore their sum is strictly convex on the relevant domain. As a consequence,  $\ell(\beta)$ is strictly monotone and $\beta$ is unique and $x^*=\nabla (g+h)^*(\nabla h(\bar x)-c-A^\top \beta^*)$. 

When $s=-1$, \eqref{eq:Bregman-min2} is a difference of convex functions. Using the notation $P$ and $Q$, it is written as 
\begin{equation}
    \inf_{x\in\R^n} P(x) - Q(Ax)\,.
\end{equation}
The existence of the solution \textcolor{black}{$x^+\in\sint\dom \tilde h\subset \sint h$} is guaranteed by Lemma~\ref{lemma:well-possedness}.
\textcolor{black}{Since $g$ is convex, $h$ is convex  differentiable, and $x^+\in\sint\dom h$, we have $\partial g+ \nabla h(x^+)=\partial (g+h)(x^+)$.} Thus, we have 
\begin{equation}\label{inclusion:x+}
   \textcolor{black}{\partial (g+ h)(x^+)}+c-\nabla h(\bar x) -A^\top(\nabla\rho(A x^+)-\nabla \rho(A\bar x))\ni0\,.
\end{equation}
Since $\mathrm{ran} A=\R^m$, $(Q\circ A)^*(y)=\begin{cases}
    Q^*(\beta)&\quad\text{if $y=A^\top \beta$ for some $\beta\in\R^m$}\\
    +\infty&\quad\text{if $y\notin\mathrm{ran} A^\top$}
\end{cases}\,.$
We apply Toland-Singer's duality to $\inf_{x\in\R^n}P(x)-H(x)$. Here, $H=Q\circ A$. Then, the dual problem to \eqref{eq:Bregman-min2} is 
\begin{equation}\label{eq:duals=-1}
    \inf_{y\in\R^m}Q^*(y)-P^*(A^\top y)\,.
\end{equation}
Let $\beta= y$. By the definition of $P$ and $Q$,  \eqref{eq:duals=-1} is equivalent to
\begin{equation}\label{p:minus1}
    \inf_{\beta\in\R^m} \rho^*(\beta+\nabla \rho(A\bar x))-(g+h)^*(\nabla h(\bar x)-c+A^\top \beta)\,.
\end{equation}
By the differentiability of $\rho^*$ and $(g+h)^*$,  $\rho^*(y+\nabla \rho(A\bar x))-(g+h)^*(\nabla h(\bar x)-c+A^\top \beta)$ is differentiable and its gradient is 
\[
\ell(\beta) \coloneqq -A\textcolor{black}{\nabla (g+h)^*}(\nabla h(\bar x)-c+A^\top \beta) + \nabla \rho^*(\beta + \nabla \rho(A\bar x))\,.
\]
Let $\beta^+=\nabla \rho(Ax^+)-\nabla\rho(A\bar x)$. \textcolor{black}{In the following, we will show the objective of \eqref{p:minus1} is differentiable at $\beta^+$. By the definition of $\beta^+$, we have $Ax^+\in \partial \rho^*(\beta^++\nabla \rho(A\bar x))$. Then, by Theorem \ref{thm:e-s interior}, we have $\beta^++A\bar x\in\dom\partial \rho^*=\sint\dom \rho^*$.}  Due to \eqref{inclusion:x+}, we have
$x^+=\partial (g+h)^*(\nabla h(\bar x)-c+A^\top\beta^+)$.  \textcolor{black}{Thus, $\nabla h(\bar x)-c+A^\top\beta^+\in \dom \partial (g+h)^*$. According to Theorem \ref{thm:e-s interior}, we have $\nabla h(\bar x)-c+A^\top\beta^+\in \dom \partial (g+h)^*=\sint \dom (g+h)^*$. Hence, the objective of \eqref{p:minus1} is differentiable at $\beta^+$.} By the definition of $\beta^+$, we have $\ell(\beta^+)=0$ and the existence of the solution to $\ell(\beta)=0$ is guaranteed.
Let $\gamma = \beta+\nabla \rho( A\bar x)$. \eqref{p:minus1} can be written as 
\[
\rho^*(\gamma) - (g+h)^*(\eta + A^\top \gamma)\,,
\]
where $\eta = \nabla h(\bar x)-c-A^\top\nabla\rho(A \bar x)$.
Hence, by Assumption~\ref{assum:update-s-minus1}, this is a strictly convex function on $\dom \ell$ and $\ell (\beta)$ is strictly monotone. Therefore, $\beta^+$ is the unique solution of $\ell(\beta)=0$.

\end{proof}

\begin{remark}
    It is possible to eliminate the requirement on the convexity of $g$ while deriving the same Bregman proximal calculus. To achieve this, it is sufficient to additionally assume that the sum of $g$ and $h$, denoted by $g+h$, is convex ($g$ is relatively weakly convex with respect to $h$) and essentially strictly convex on its domain.
\end{remark}
\begin{ex}
     By setting $h=\frac{1}{2}\norm[]{\cdot}^2$ and $\rho=\frac{1}{2}\norm[]{\cdot}^2$, we retrieve the proximal calculus developed in \cite{becker2019quasi}.
\end{ex}

\subsection{Root-finding problem}\label{section:rootfinding}
The solution of the root-finding problem in \eqref{eq:root-finding} influences the efficiency of the reduction in Theorem \ref{thm:Bregman proximal calculus}. In this subsection, we consider the space $\mathcal Y=\R^m$ and a root-finding problem with $\map{\ell}{\R^m}{\R^m}$. We adopt the same method used to solve the root-finding problem in \cite{becker2019quasi}, that is, a semi-smooth Newton method which was inspired by \cite{facchinei2003finite}.
This method requires semi-smoothness of $\ell$ and uses the Clarke subdifferential of  $\ell$ at $\beta^{(k)}$ \cite[Definition 7.4.2]{facchinei2003finite}. We introduce an additional Assumption \ref{assum:root-finding} for the root-finding problem to ensure that $\ell$ is semi-smooth.
If $\ell$ is semi-smooth and every element of its Clarke Jacobian $\partial^C \ell(\beta^+)$ at the solution $\beta^+$ (which is unique by Theorem~\ref{thm:Bregman proximal calculus}) is non-singular, then the inexact semi-smooth Newton method described in Algorithm~\ref{Alg:Semismooth} (analogous to \cite{becker2019quasi}) can be applied and it enjoys locally superlinear convergence.
\begin{algorithm}[htp]
\caption{Semi-smooth Newton method to solve $\ell(\beta)=0$}\label{Alg:Semismooth}
\begin{algorithmic}

\Require A point $\beta^{(0)}\in\R^m$. $N$ is the maximal number of iterations. $(\eta_k)_{k\in\N}\subset\R_+$ is uniformly bounded by some $\bar \eta>0$.
\State \textbf{Update for $k = 0,\cdots,N$}:
\If{$\ell(\beta^{(k)})=0$}
    \State \textbf{stop}
\Else{}
    \State Select $G_k\in\partial^C \ell(\beta^{(k)})$ and compute $\beta^{(k+1)}$ such that
    \[\ell( \beta^{(k)})+G_k( \beta^{(k+1)}-\beta^{(k)})=e_k\,,\]
    \State where $e_k\in\R^m$ is an error term satisfying $\norm[]{e_k}\leq \eta_k\norm[]{G_k}$ and $\eta_k\geq 0$.
\EndIf

\State \textbf{End}
\end{algorithmic}
\end{algorithm}
Though semi-smoothness seems restrictive, \cite{bolte2009tame} has shown that the broad class of tame (or definable) locally Lipschitz functions is semi-smooth. We refer to \cite{ioffe2009invitation,bolte2009tame} for the definitions of tameness and definable mapping. In many applications like those of the following sections, semi-smoothness of $\ell(\beta)$ is always satisfied.
We need the following definition before introducing  Assumption~\ref{assum:root-finding}.
\begin{definition}
    $f\in\Gamma_0(\R^n)$ is called essentially locally strongly convex if for any compact and convex $K\subset \dom\partial f$, $f$ is strongly convex on $K$.
\end{definition}
\begin{ex}\label{ex:entropy}
We list several examples that are essentially locally strongly convex:
\begin{enumerate}
    \item Energy entropy: $f(x)=\frac{1}{2}\norm[]{x}^2$;
    \item Burg's entropy: $f(x)=-\sum_{i=1}^n\log x_i$ with $\dom\partial f=\R^n_{++}$;
    \item Boltzmann-Shannon entropy: $f(x)= \sum_{i=1}^nx_i\log x_i $ with $\dom\partial f=\R^n_{++}$;
    \item Hellinger entropy: 
    $f(x) = - \sum_i \sqrt{1-x_i^2}$ with $\dom f= [-1,1]^n$ and $\dom \partial f  = (-1,1)^n$.
\end{enumerate}
 Besides, any summation of the above functions with convex functions is still essentially locally strongly convex. So is any composition $f(Ax)$ with a linear mapping $A$ where $A\in\R^{n\times n}$ is invertible.
\end{ex}

\begin{assum}\label{assum:root-finding}
\begin{enumerate}
    \item $g$, $h$ and $\rho$ are tame (resp. definable) \item $h$ and $\rho$ are essentially locally strongly convex.
\end{enumerate}
\end{assum}
\begin{remark}
    $-\log x$ is definable in the log-exp $o$-minimal structure (see \cite{van1996geometric} and \cite[Example 2]{bolte2009tame}). Moreover, all entropies in Example~\ref{ex:entropy} are definable.
\end{remark}

Tameness of these functions will transfer to $\ell$ in finite dimension (using for instance the Tarski-Seidenberg theorem\cite{ioffe2009invitation}.) We will argue why Assumption~\ref{assum:root-finding} is sufficient to guarantee semi-smoothness of $\ell$ thanks to the following two lemmas.
\begin{lemma}\label{lemma:tame_semi-smooth}
    Any locally Lipschitz tame (resp. definable) mapping $\map{F}{U}{\R^m}$ ($U\subset \R^m$) is semi-smooth.
\end{lemma}
\begin{proof}
     We refer to \cite[Theorem 1]{bolte2009tame}.
\end{proof}
\begin{lemma}\label{lemma:local-lip}
    Let Assumption~\ref{assum:update-step} hold. If $h$ and $\rho$ are essentially locally strongly convex, then $\ell$ defined in \eqref{eq:root-finding} is locally Lipschitz.
\end{lemma}
\begin{proof}
    Due to the essential local strong convexity of $h$, $g+h$ is essentially locally strongly convex. Thus, for each compact $K\subset\dom\partial (g+h)$ and each compact $K^\prime\subset\R^n$ such that $K^\prime\cap \partial (g+h)(y)\neq\emptyset$ for all $y\in K$, there exists $\sigma>0$ such that 
    \[(g+h)(y^\prime)\geq (g+h)(y)+\scal{u}{y^\prime-y}+\frac{1}{2}\sigma\vert\vert y^\prime-y\vert\vert^2\]
    for all $y^\prime, y\in K$, and all $u\in\partial (g+h)(y)\cap K^\prime$. By Assumption~\ref{assum:update-step}, we can deduce that $(g+h)^*\in\Gamma_0(\R^n)$. Thus, all conditions for \cite[Theorem 4.1]{goebel2008local} are satisfied and $\nabla (g+h)^*$  is locally Lipschitz on $\sint\dom (g+h)^*$. Since,  by assumption, we have that $\rho$ is essentially locally strongly convex, we get from \cite[Corollary 4.4]{goebel2008local}, that $\nabla \rho^*$ is locally Lipschitz continuous. In view of \eqref{eq:root-finding}, we can conclude that $\ell$ is locally Lipschitz.
\end{proof}

\begin{lemma}\label{lemma:non-singular l}
    Let Assumptions~\ref{assum:update-step}, ~\ref{assum:update-s-minus1} and ~\ref{assum:root-finding} hold. Then the mapping $\ell$ as defined in \eqref{eq:root-finding} is a tame (resp. definable) mapping. Moreover, it is semi-smooth. If, additionally assume that $
    \rho^*$ and $\rho^*(\gamma)-(g+h)^*(\eta+A^\top\gamma)$ are locally strongly convex for any $\eta\in\R^n$. all elements of $ \partial^C\ell(\beta^+)$ are non-singular where $\beta^+$ is the unique solution of $\ell(\beta)=0$. 
\end{lemma}
\begin{proof}
    Since $g$, $h$ and $\rho$ are tame (resp. definable) functions, the subdifferentials $\partial g$ and $\partial h$ are tame (definable) mapping as well as their inverse $(\nabla h + \partial g)^{-1}$ and $\partial \rho ^{-1}$ (\cite{ioffe2009invitation}). Thus, $\ell$ is tame (resp. definable). It then follows from Assumption~\ref{assum:root-finding} and Lemma~\ref{lemma:tame_semi-smooth} that $\ell$ is semi-smooth. Due to the local strong convexity of $\rho^*$ and $\rho^*(\gamma)-(g+h)^*(\eta+A^\top\gamma)$, it follows from the definiton of $\ell$ that $\ell$ is locally strongly monotone. As a consequence, we have all elements of $\partial^C \ell$ are non-singular. 
\end{proof}

\begin{theorem}
    \label{semi-smooth-Newton}
     Let Assumptions~\ref{assum:update-step},~\ref{assum:update-s-minus1} and~\ref{assum:root-finding} hold. Then, there exists $\bar \eta$ such that if $\eta_k\leq \bar \eta$ for every $k$, there exists a neighborhood of $\beta^+$ such that for all $\beta^{(0)}$ in that neighborhood, the sequence generated by Algorithm~\ref{Alg:Semismooth} is well defined and converges to $\beta^+$ linearly. If $\eta_k\to 0$, the convergence is superlinear.
\end{theorem}
\begin{proof}
The claim follows from \cite[Theorem 7.5.5]{facchinei2003finite} since all required conditions there are ensured thanks to Lemma~\ref{lemma:non-singular l}.
\end{proof}
\section{Application to Bregman Proximal Methods}
In this section, we consider solving {the following} composite problem:
 \begin{equation}\label{problem:abstract-compo-prob}
   \begin{split}
       &\inf_{x\in \mathcal{S}\subset \R^n} \Phi(x)\coloneqq g(x) + f(x)\,,
   \end{split}
   \end{equation}
 Here, in addition to Assumption~\ref{assum:update-step}, we assume that $f\in\Gamma_0(\R^n)$, $\mathcal{S}=\cl\dom \tilde h$, $f$ is differentiable on $\sint\dom \tilde h$.
 A common method to solve \eqref{problem:abstract-compo-prob} is the following Bregman proximal gradient method (BPG Algorithm~\ref{Alg:oldalg}).
 \begin{algorithm}[H]
\caption{Bregman proximal gradient method (BPG)}\label{Alg:oldalg}
\begin{algorithmic}
\Require $N \geq 0$, $x_0\in \sint\dom\tilde h$, stepsizes $\lambda_k>0$.
\State \textbf{Update for $k = 0,\cdots,N$}:
\begin{enumerate}
    \item[]  \begin{equation}\label{Alg2:update}
        x_{k+1}= (\lambda_k\partial g+ \nabla \tilde h)^{-1}(\nabla \tilde h(x_k) -\lambda_k\nabla f(x_k))\,.
    \end{equation}
    
\end{enumerate}
\State \textbf{End}
\end{algorithmic}
\end{algorithm}
To exploit either the geometry of $\mathcal{S}$ or the smooth function $f$, two types of kernels will be considered. Our Bregman proximal calculus developed in Section \ref{section:Bregman Calculus} allows us to efficiently compute \eqref{Alg2:update} with those variants of Bregman divergences. 
\subsection{Case 1: A composite problem with linear inequality constraints}
Consider the optimization problem:
   \begin{equation}\tag{$\mathcal{P}_1$}\label{problem:lin-ineq-compo-prob}
   \begin{split}
       &\min_{x\in \mathcal{C}\subset \R^n} \Phi(x)\coloneqq g(x) + f(x)\\
       &\mathrm{subject\ to}\quad x\in\set{z\in\R^n\vert Az\geq b}\,,
   \end{split}
   \end{equation}
   where \textcolor{black}{$g$ and $f$ belong to $\Gamma_0(\R^n)$, $\map{A}{\R^n}{\R^m}$, $b=(b_1,b_2,\ldots,b_m)\in \R^m$,}  and the following conditions hold:
       \begin{enumerate}
           \item $h\in\mathrm{Leg}(\R^n)$;
            \item $\mathcal{C}={\cl} \dom h$ and $\dom g\cap\sint \dom h\cap \sint\set{z\in\R^n\vert Az\geq b}\neq \emptyset$;
           \item $f$ is differentiable on $\sint \dom h\cap\sint \set{z\in\R^n\vert Az\geq b}$;
           \item $f$ is $L$-relatively smooth w.r.t $h$;
           \item $g+h$ is supercoercive.          
       \end{enumerate}
   
    We can then apply the BPG method to \eqref{problem:lin-ineq-compo-prob}, using the entropy
   \begin{equation*}
        \tilde h=h+\rho\circ A\,,\quad \text{where}\ \rho(y)\coloneqq\sum^{m}_{i=1} (y_i-b_i)\log (y_i-b_i)\,.
   \end{equation*}
   
   Here, we have $\mathcal{S}=\mathcal{C}\cap \set{x\vert Ax\geq b}=\cl\dom  \tilde h$. $\sint\dom (\rho\circ A)=\sint\set{x\vert Ax>b}$. Thus, Assumption~\ref{assum:update-step}\ref{assum1:interior} is satisfied. Assumption~\ref{assum:update-step}\ref{assum:leg} is satisfied,  due to the closedness of the
Legendre class under the sum and composition with a linear operator.  Since $g+h$ is supercoercive and $\rho$ is bounded from below, $g+\tilde h$ is supercoercive. Then, Assumption~\ref{assum:update-step}\ref{assum:supercoercive} is satisfied. Therefore, all conditions in Assumption~\ref{assum:update-step} hold. 
\begin{ex}
   Let $\mathcal{C}=\R^n$. If $f$ is $L$-smooth, we define $h =\frac{1}{2}\norm[]{\cdot}^2$, $A=0$ and $b=0$. As a result, the Bregman divergence $D_{h}$ simplifies to the squared norm and we recover the classic proximal gradient descent method.  
\end{ex} 
Let $1-\lambda_k L\geq\delta>0$ and $\lambda_k \geq \underline{\kappa}>0$ for any $k\in\N$ where $\underline{\kappa}\in\R_+$. The composite problem \eqref{problem:lin-ineq-compo-prob} can be solved by Algorithm \ref{Alg:oldalg}, with the trajectory of $\seq[k\in\N]{x_k}$ remaining in the in $\sint S \subset \sint C$ (see Lemma~\ref{lemma:well-possedness}).
 We employ our Bregman proximal calculus as developed in Theorem \ref{thm:Bregman proximal calculus}. For the practical reason that the root-finding problem is not always solved accurately, we propose three criteria to control the errors of the roots.

The subsequent algorithm provides a more detailed explanation and admits an error in $\beta_k$ arising from inexactly solving the root-finding problem.
 \begin{algorithm}[H]
\caption{Inexact Bregman Proximal Gradient Method}\label{Alg:inexatAlg1}
\begin{algorithmic}

\Require $N \geq 0$, $x_0\in \sint\dom\tilde h$, stepsizes $\lambda_k>0$, $\beta_{-1}=0$
\State \textbf{Update for $k = 0,\cdots,N$}:
\begin{enumerate}
    \item\label{algIBPG:step1}  Set $\beta^{(0)}_k = \beta_{k-1}$  
    \item\label{algIBPG:step2}  $\beta_k$ inexactly solves the root-finding problem $\ell_k(\beta)=0$ where $\ell_k$ is defined in \eqref{eq:root-finding-fixbregman}, by running the semi-smooth Newton method(Algorithm~\ref{Alg:Semismooth}) starting at the initial point $\beta=\beta_k^{(0)}$ until \eqref{criteria:c0}, \eqref{criteria:c1} and \eqref{criteria:C2} are satisfied.
    \item\label{algIBPG:step3} ${x}_{k+1}= (\lambda_k \partial g + \nabla h)^{-1}(\nabla h(x_k) -\lambda_k\nabla f(x_k)- A^\top \beta_k)$.  \Comment{(Evaluating $x_{k+1}$ with $\beta_k$)}
\end{enumerate}
\State \textbf{End}
\end{algorithmic}
\end{algorithm}
Here, Step~\ref{algIBPG:step1} initializes the root-finding subproblem by $\beta_{k-1}$. Then,  Step~\ref{algIBPG:step2} solves the root-finding problem via semi-smooth Newton methods until the stopping criteria is satisfied. Step~\ref{algIBPG:step3} stems from \eqref{eq:simpleevaluation-banach} using $\beta_k$ from step~\ref{algIBPG:step2}. 
According to Theorem \ref{thm:Bregman proximal calculus}, the root-finding problem in Algorithm \ref{Alg:inexatAlg1} is formulated by the following $m$-dimensional mapping:
\begin{equation}\label{eq:root-finding-fixbregman}
    0=\ell_k(\beta)\coloneqq -A\partial (\lambda_k g +h)^{*}(\nabla h(x_k)-\lambda_k\nabla f(x_k)-A^\top \beta) + \nabla\rho^{*}(\beta+\nabla\rho(Ax_k))\,,
\end{equation}
which is strictly monotone on $\R^m$ as long as Assumption \ref{assum:update-step} holds and it is $m$-dimensional. Thus, when the number of inequality constraints is small relative to $n$, the resulting subproblem is low-dimensional. To address the root-finding problem, for example, one can employ the semi-smooth Newton method provided that \eqref{eq:root-finding-fixbregman} is semi-smooth, which is discussed in detail in the  Section \ref{section:rootfinding}. 

Note that the error on $\beta_k$ must not be confused with the error $e_k$ in Algorithm 1. We now discuss three stopping error criteria on $\beta_k$. These are natural and can checked explicitly in practice. Let $E_k\coloneqq \beta_k +\nabla\rho(Ax_k)-\nabla\rho(\nabla\rho^{*}(\beta_k+\nabla\rho(Ax_k))-\ell_k(\beta_k))$ and $F_k\coloneqq Ax_k+\ell_k(\beta_k)-\nabla\rho^{*}(\beta_k+\nabla\rho(Ax_k))$. The subproblem must be solved until the following criteria are satisfied:
\begin{enumerate}
    \item[] 
    \begin{equation}\tag{C1}\label{criteria:c0}
        \ell_k(\beta_k)<\nabla \rho^*(\beta_k+\nabla \rho(Ax_k ))-b\,,
    \end{equation}
    \item[] \begin{equation}\tag{C2}\label{criteria:c1}
        \vert\scal{ E_k}{F_k}\vert\leq \frac{c\lambda_k\sigma_{k-2}}{2\lambda_{k-1}\sigma_{k-1}} D_{\tilde h}(x_{k-1},x_k)\,,\mathrm{where}\ 0<c\leq1,\ \sigma_k=\sum_{i=1}^{k}\lambda_i\,,
    \end{equation}
    \item[] \begin{equation}\tag{C3}\label{criteria:C2}
        \norm[2]{E_k}\leq D_{\tilde h}(x_k,x_{k-1})\,.
    \end{equation}
\end{enumerate}    
\begin{remark}
    The notation `$<$' in \eqref{criteria:c0} is elementwise. This condition guarantees that $x_\kp$ satisfies the affine inequality constraint. criteria~\ref{criteria:c1} and~\ref{criteria:C2} are imposed from $k\geq 3$. Wlog, we set $E_k=0$ and $F_k=0$ for $k=1,2$.
\end{remark}

First, we show that as long as \eqref{criteria:c0} is satisfied for each $k\in\N$, the trajectory generated by Algorithm~\ref{Alg:inexatAlg1} remains strictly in the feasible set.
\begin{lemma}\label{lemma:criterion of feasibility}
    If \eqref{criteria:c0} holds true, then the corresponding $x_{k+1}$ satisfies $A x_{k+1}>b$.
\end{lemma}
\begin{proof}in view of \eqref{criteria:c0}, we obtain that
    \begin{equation}
    \begin{split}
         b- Ax_{k+1} &= \ell_k(\beta_k)+b - \nabla \rho^{*}(\beta_k+\nabla \rho(Ax_k ))<0\,.\\
    \end{split}
    \end{equation}
\end{proof}
 According to Theorem~\ref{semi-smooth-Newton}, given $\eta_k$ bounded or $\eta_k\to 0$, the semi-smooth Newton method generates a sequence $\beta_k^{(i)}\to \hat \beta_k$ where $\ell_k(\hat \beta_k )=0$. Since $\hat \beta\in \dom\ell$, $\hat \beta\in\dom\partial \rho^*\cap\dom \partial (\lambda_k g+h)^*$.  We claim that $\ell_k(\beta_k^{(i)})\to 0$ as $i\to \infty$. This follows from the continuity of the $\nabla (\lambda_k g+h)^*$ and $\rho^*$ on $\dom\partial \rho^*\cap\dom \partial (\lambda_k g+h)^*$.
 
\begin{lemma}\label{lemma:existence of inexact root.}
Consider the $k$-th iteration and suppose that
$x_k\neq x_{k-1}$. Let $\set{\beta_k^{(i)}}_{i\in\N}$ be a sequence generated by a subproblem solver such that $\beta_k^{(i)}\to\hat\beta_k$ where $\ell_k(\hat\beta_k)=0$. Then, there exists  $N\in\N$ such that for any $i \geq N$, $\beta_k^{(i)}$ satisfies \eqref{criteria:c0}, \eqref{criteria:c1} and \eqref{criteria:C2}.
\end{lemma}
\begin{proof}
    We consider the subproblem (root-finding) of $k$-th iterations. Suppose $\hat \beta_k$ is the exact solution s.t $\ell_k(\hat \beta_k)=0$ and the associated $\hat x_{k+1}$ is defined as $\hat x_{k+1}\coloneqq(\lambda_k\partial g+\nabla h)^{-1}(\nabla h(x_k)-\lambda_k\nabla f(x_k)-A^\top  \hat \beta_k)$. Hence, $\hat \beta_k = \nabla \rho(A\hat x_{k+1} )-\nabla\rho(A x_k )$. According to Lemma \ref{lemma:well-possedness}, $\hat x_{k+1}\in \sint \dom \tilde h$.   We assume $(\beta\iter i_{k})_{i\in\N}$ is a sequence generated by some subproblem solver (i.e. semismooth newton method which enjoys superliear local convergence) such that $\beta \iter i_{k}\to \hat\beta_k \in \R^m$ as $i\to \infty$. 
    We set $\tilde x\iter i_\kp\coloneqq (\lambda_k\partial g+\nabla h)^{-1}(\nabla h(x_k)-\lambda_k\nabla f(x_k)-A^\top \beta\iter i_{k})$. Since $(\lambda_k g+h)^*$ is essentially smooth in $\sint\dom(\lambda_k  g+h)^*$, Theorem~\ref{thm:continuityofgradient} implies that $\nabla (\lambda_k g+h)^*$ is continuous on $\sint\dom(\lambda_k g+h)^*$. Hence, $\tilde x_k^{(i)}\to \hat x_k $ as $i\to \infty$. It implies $\epsilon\iter i_{k}\coloneqq \ell_k(\beta\iter i_k)$ converges to $0$ as $i\to \infty$. Moreover, due to the fact $\exp(\beta_k^{(i)}+\log(Ax_k-b))\to \exp(\hat \beta_k+\log(Ax_k-b))>0$ as $i\to \infty$, \eqref{criteria:c0} is satisfied asymptotically, i.e. there exists $N_1\in\N$ such that $\forall i\geq N_1$, \eqref{criteria:c0} holds.
    
    Then, by the formulation of $\ell_k(\beta)$, we obtain 
    \begin{equation}
        \beta\iter i_{k}=\nabla \rho(A\tilde x\iter i_{k+1} +\epsilon\iter i_k)-\nabla \rho(A x_k )\,.
    \end{equation}
    Let $E\iter i_k\coloneqq \beta_k\iter i +\nabla\rho(Ax_k)-\nabla\rho(\nabla\rho^{*}(\beta_k\iter i+\nabla\rho(Ax_k))-\ell_k(\beta_k\iter i))= \beta_k\iter i - (\nabla \rho (A\tilde x\iter i_{k+1} )-\nabla \rho(Ax_k  ))$. By the definition of $\ell_k(\beta)$ and $\epsilon_k^{(i)}\to 0$ as $i\to+\infty$, we have that
    \begin{equation*}
    \begin{split}
        \norm[]{E_k\iter i} &= \norm[]{-\beta\iter i_k+ \nabla \rho(A\tilde x_{k+1}\iter i )-\nabla \rho(Ax_k  )}\\
        &=\norm[]{\nabla \rho(A\tilde x\iter i_{k+1} +\epsilon\iter i_{k})-\nabla\rho(A\tilde x\iter i_{k+1})}\to 0, \quad \text{as}\, i\to+\infty\,,\\
    \end{split}
    \end{equation*}
    since $\rho$ is continuously differentiable. Thus, there exists a sufficiently large $N_2$ such that $\forall i\geq N_2$, 
    \begin{equation*}
        \begin{split}
            \vert\scal{A^\top  E_k\iter i}{x_k-\tilde x\iter i_{k+1}}\vert &\leq \frac{c\lambda_k\sigma_{k-2}}{2\lambda_{k-1}\sigma_{k-1}} D_{\tilde h}(x_{k-1},x_k)\,,\\
            \text{and}\, \norm[]{E_k\iter i}\leq D_{h+\tilde \rho}(x_k,x_{k-1})\,.
        \end{split}
    \end{equation*}
    We set $x_{k+1}=\tilde x_{k+1}\iter i$ and $\beta_k=\beta_k\iter i$ for some $i\geq N_{2}$. We also set $E_k=E_k\iter i$ and $F_k =A( x_k-\tilde x_{k+1}\iter i)$. Thus, \eqref{criteria:c1} and \eqref{criteria:C2} are satisfied.  For the $k$-th iteration, let $N=\max\{N_1,N_2\}$, then $\forall i \geq N$, $\beta^{(i)}_k$ satisfies \eqref{criteria:c0}, \eqref{criteria:c1} and \eqref{criteria:C2}.
\end{proof}
\subsubsection{Convergence analysis of Algorithm~\ref{Alg:inexatAlg1}}
Now, we discuss the convergence of  Algorithm \ref{Alg:inexatAlg1}. Before proceeding to details, we need the following useful lemma.
\begin{lemma}\label{lemma:f-LDh}
$f$ is relatively smooth with respect to $\tilde h$.
\end{lemma}
\begin{proof}
Since $f$ is $L$-relatively smooth with respect to $h$,  $f$ is  $L$-relatively smooth with respect to $ \tilde h=h + \rho\circ A$ as well.
\end{proof}
In the rest of this section, we adapt the arguments \textcolor{black}{from} \cite{bauschke2017descent} to establish convergence guarantee of Algorithm~\ref{Alg:inexatAlg1}.
\begin{lemma}[descent inequality with an error term]\label{lemma:descent-with-error-term}
For any $u\in\dom g\cap\dom  \tilde h$,
    \begin{equation}\label{ineq:descent-error-term}
        \lambda_k\left(\Phi(x_{k+1}) - \Phi(u)\right)\leq D_{\tilde  h}(u,x_k) - D_{ \tilde h}(u,x_{k+1}) - (1-\lambda_k L) D_{\tilde  h}(x_{k+1},x_k) + \scal{A^\top  E_k}{u-x_{k+1}}\,.
    \end{equation}
\end{lemma}
\begin{proof}
By the update step of $x_\kp$ and the definition of $E_k$, we note that $$E_k= \beta_k-\nabla \rho(Ax_{k+1})+\nabla\rho(Ax_k)\,.$$
From
    \begin{equation*}
    x_\kp = (\lambda_k \partial g + \nabla  h)^{-1}(\nabla  h(x_k) -\lambda_k \nabla f(x_k) - A^\top  \beta_k)\,,
    \end{equation*}
    we can deduce that:
    \begin{equation*}
        0\in \lambda_k\partial g(x_\kp) + \lambda_k \nabla f(x_k) + \nabla h(x_\kp) -\nabla h(x_k) +A^\top \beta_k\,.
    \end{equation*}
    Since $ g$ is convex, we obtain
    for any given $u\in \dom h$, 
    \begin{equation}\label{ineq:descent-phi-Dhk}
    \begin{split}
         &\lambda_k g(x_{k+1})-\lambda_k g(u) \\&\leq \scal{ -\nabla h(x_{k}) + \nabla h(x_{k+1}) + A^\top \beta_k +\lambda_k\nabla f(x_k) }{u-x_{k+1}}\\
         &= \scal{ -\nabla h(x_{k}) + \nabla h(x_{k+1}) + A^\top \nabla \rho(Ax_\kp) - A^\top \nabla\rho(Ax_k) + A^\top  E_k +\lambda_k\nabla f(x_k) }{u-x_{k+1}}\\
           & = D_{\tilde h}(u,x_k) - D_{\tilde h}(u,x_{k+1}) -  D_{\tilde h}(x_{k+1},x_k) + \scal{ A^\top  E_k }{u-x_{k+1}}+\scal{\lambda_k\nabla f(x_k)}{u-x_{k+1}}\,.\\
    \end{split}
    \end{equation}
    Here, the last equation uses Lemma~\ref{Lemma:three points}.
    According to Lemma \ref{Lemma:three points} with $x=x_{k+1}$, $y=u$, $z=x_k$, convexity of $f$, Lemma \ref{lemma:f-LDh} and \eqref{ineq:descent-phi-Dhk}, we obtain the result.
\end{proof}
Based on Lemma~\ref{lemma:descent-with-error-term}, we obtain the convergence rate of the function values.
\begin{theorem}[Convergence]\label{thm:conv-of-value-fixed-bregman-pp}
    Let $0<\lambda_k\leq \frac{1-\delta}{L}$ for $\delta\in(0,1)$. If \eqref{criteria:c0}, \eqref{criteria:c1} and \eqref{criteria:C2}  hold true for each iteration $k\in\N$, then $\sum_{k=1}^\infty D_{\tilde h}(x_k,x_{k+1})<+\infty$ and $\sum_{k=1}^\infty D_{\tilde h}(x_\kp,x_{k})<+\infty$. Additionally, if $\Phi+ i_{\mathcal S}$ is coercive and $\lambda_k\equiv \lambda$ is a constant, then  Algorithm \ref{Alg:inexatAlg1} has a global convergence rate $$\Phi(x_{k+1})-\Phi(u)\leq \frac{D_{\tilde h}(u,x_1)+\sum_{k=1}^\infty D_{\tilde h}(x_\km,x_k)+R\norm[]{A}\sum_{k=1}^\infty D_{\tilde h}(x_k,x_{k-1})}{k\lambda}\,,$$
    where $R$ is the diameter of $\set{x\in\mathcal S\vert \Phi(x)\leq \Phi(x_1)+\frac{1}{\lambda}D_{\tilde h}(x_1,x_0)}$ and $u\in\argmin_\mathcal{S}\Phi$.
\end{theorem}
\begin{proof}
    According to \eqref{criteria:c1}, setting $u=x_{k}$ in Lemma~\ref{lemma:descent-with-error-term}, we obtain
    \begin{equation}\label{ineq:Conv-descent}
        \lambda_k(\Phi(x_{k+1})) - \lambda_k(\Phi(x_k)) \leq -D_{\tilde h}(x_{k},x_\kp) - \delta D_{\tilde h}(x_\kp,x_{k} )+\frac{c\lambda_{k}\sigma_{k-2}}{2\lambda_{k-1}\sigma_{k-1}}D_{\tilde h}(x_{k-1},x_k)\,.
    \end{equation}
    As $\sigma_k$ is increasing, \eqref{ineq:Conv-descent} implies that 
    \begin{equation}\label{ineq:Conv-descent2}
\lambda_k(\Phi(x_{k+1})) - \lambda_k(\Phi(x_k)) \leq -D_{\tilde h}(x_{k},x_\kp) - \delta D_{\tilde h}(x_\kp,x_{k} )+\frac{c\lambda_{k}}{2\lambda_{k-1}}D_{\tilde h}(x_{k-1},x_k)\,.
    \end{equation}
    We consider a Lyapunov function $V_k=\phi(x_k)-\min_{x\in \mathcal{S}}\phi(x)+\frac{1}{\lambda_{k-1}}D_{\tilde h}(x_{k-1},x_k)$. Since $D_{\tilde h}(\cdot,\cdot)$ is positive, we can derive from \eqref{ineq:Conv-descent2} that 
    \begin{equation}
        V_{k+1}\leq V_{k}-\frac{(2-c)}{2\lambda_{k-1}}D_{\tilde h}(x_{k-1},x_k)-\frac{\delta}{\lambda_k} D_{\tilde h}(x_\kp,x_k)\,.
    \end{equation}
    Thus, $V_k$ converges. Since $V_k\geq 0$ for any $k\in\N$, we can conclude that  $D_{\tilde h}(x_{k-1},x_k)$ is summable and converges to $0$. Since $\lambda_k<\frac{1}{L}$, $D_{\tilde h}(x_{k+1},x_k)$ is summable as well. Hence, $\Phi(x_k)-\min_{x\in\mathcal S}\Phi(x)$ converges to some limit and for any $k\in\N$, $\phi(x_k)\leq \min_{x\in\mathcal S}\Phi(x)+V_1$.  Since $\Phi+i_{\mathcal S}$ is coercive, $x_k$ is bounded. 
    
  Let $\lambda_k\equiv \lambda$. From \eqref{ineq:descent-error-term} and \eqref{criteria:C2}, we can derive the following inequality, for  $u\in \argmin_\mathcal{S}\Phi$ (where $\mathcal{S}\subset \dom h$ by assumption),
    \begin{equation}\label{ineq:sigma-descent-u}
        \begin{split}
            \lambda\Phi(x_{k+1}) - \lambda \min_{\mathcal S}\Phi &\leq D_{\tilde h} (u,x_k) - D_{\tilde h}(u,x_{k+1}) -\delta D_{\tilde h}(x_{k+1},x_k)+ R\norm[]{A}\norm[]{E_k}\\
             &\leq D_{\tilde h} (u,x_k) - D_{\tilde h}(u,x_{k+1}) -\delta D_{\tilde h}(x_{k+1},x_k)+ R\norm[]{A}D_{\tilde h}(x_k,x_{k-1})\,.\\
        \end{split}
    \end{equation}
    Summing \eqref{ineq:sigma-descent-u}, we obtain
    \begin{equation}\label{ineq:conv-u}
        \begin{split}
            \sum_{k=1}^N\lambda_k\Phi(x_{k+1}) - N\lambda \min_{\mathcal S}\Phi &\leq D_{\tilde h} (u,x_1) - D_{\tilde h}(u,x_{N+1})+ R\norm[]{A}\sum_{k=1}^{N}D_{\tilde h}(x_k,x_{k-1})\,.\\
        \end{split}
    \end{equation}
    Adding $\sum_{k=1}^N D_{\tilde h}(x_\km,x_k)$ to both sides of \eqref{ineq:conv-u}, we derive from the monotonicity of $V_k$ that 
    \begin{equation}
        \lambda NV_N\leq \lambda\sum_{k=1}^N V_k\leq D_{\tilde h}(u,x_1) + \sum_{k=1}^N D_{\tilde h}(x_\km,x_k) + R\norm[]{A}\sum_{k=1}^{N}D_{\tilde h}(x_k,x_{k-1})\,.
    \end{equation}
    As a consequence,
    \begin{equation}
        \Phi(x_{N})-\min_{\mathcal S}\Phi\leq V_N\leq \frac{  D_{\tilde h}(u,x_1) + \sum_{k=1}^\infty D_{\tilde h}(x_\km,x_k) + R\norm[]{A}\sum_{k=1}^{\infty}D_{\tilde h}(x_k,x_{k-1}) }{N\lambda }
    \end{equation}
    
\end{proof}
Now, we would like to prove pointwise  convergence.
First, a subsequential convergence is achieved by $(x_k)_{k\in\N}$ generated from Algorithm~\ref{Alg:inexatAlg1}.
\begin{theorem}[Subsequential convergence of iterates]\label{thm:fix-bregman-seq-conv}
Let \eqref{criteria:c0}, \eqref{criteria:c1} and \eqref{criteria:C2}  hold true for each iteration $k\in\N$. Suppose $\Phi+i_{\mathcal{S}}$ is coercive.   Then any limit point of $\seq[k\in\N]{x_k}$ is a solution to \eqref{problem:lin-ineq-compo-prob}. Furthermore, if we additionally assume \eqref{problem:lin-ineq-compo-prob} has a unique solution, then the sequence $\seq[k\in\N]{x_k}$ converges to this solution.
\end{theorem}
\begin{proof}
    The proof is from \cite[Theorem 2]{bauschke2017descent}.
\end{proof}
In order to obtain global convergence, we have to introduce an additional assumptions which are also adopted by several related papers for example,  \cite{bauschke2017descent}:
\begin{assum}\label{Assum:A1}
\begin{itemize}
\item If $\set{x_k}_{k\in\N}$ converges to some $x$ in $\dom h$ then $D_h(x,x_k)\to 0$.
    \item If $x$ is in $\dom \tilde h$, and if $\set{x_k}_{k\in\N}$ is such that $D_{\tilde h}(x,x_k)\to 0$, then $x_k\to x$.
\end{itemize}
\end{assum}

\begin{theorem}[Global convergence]
Let Assumption~\ref{Assum:A1} holds. Assume $\Phi(x)+i_{\mathcal{S}}$ is coercive and $\overline{\dom} \tilde h = \dom \tilde h$. Then, the sequence $(x_k)_{k\in\N}$ generated by Algorithm \ref{Alg:inexatAlg1} converges to  some solution $x^*$.
\end{theorem}
\begin{proof}
    We adapt the proof of  \cite[Theorem 2]{bauschke2017descent}.
    \eqref{ineq:sigma-descent-u} implies that for any $u\in \argmin_ \mathcal{S}\Phi(x)$,
    \begin{equation}\label{ineq:descent-Dk}
    \begin{split}
        D_{\tilde h}(u,x_\kp)&\leq D_{\tilde h}(u,x_k) + \lambda_k(\Phi(u)-\Phi(x_\kp)) + R\norm[]{A}D_{\tilde h}(x_k,x_{k-1})\\
        &\leq D_{\tilde h}(u,x_k) + R\norm[]{A}D_{\tilde h}(x_k,x_{k-1})\,.\\
    \end{split}
    \end{equation}
  
    Since the term $R\norm[]{A}D_{\tilde  h}(x_k,x_{k-1})$ is summable by Theorem~\ref{thm:conv-of-value-fixed-bregman-pp}, we can derive from \eqref{ineq:descent-Dk} that $D_{\tilde h}(u,x_k)$ is convergent for all minimizer $u$. Since $\Phi+i_{\mathcal S}$ is coercive, there exists a cluster $x^*\in\mathcal{S}=\overline{\dom} \tilde h=\dom \tilde h$ of $\set{x_k}_{k\in\N}$. By Assumption~\ref{Assum:A1} and using the same argument from \cite{bauschke2017descent}, we can conclude $x_k$ converges to $x^*$.
\end{proof}
\subsubsection{Experiments}
\begin{figure}[h]

\centering
\includegraphics[width=7cm]{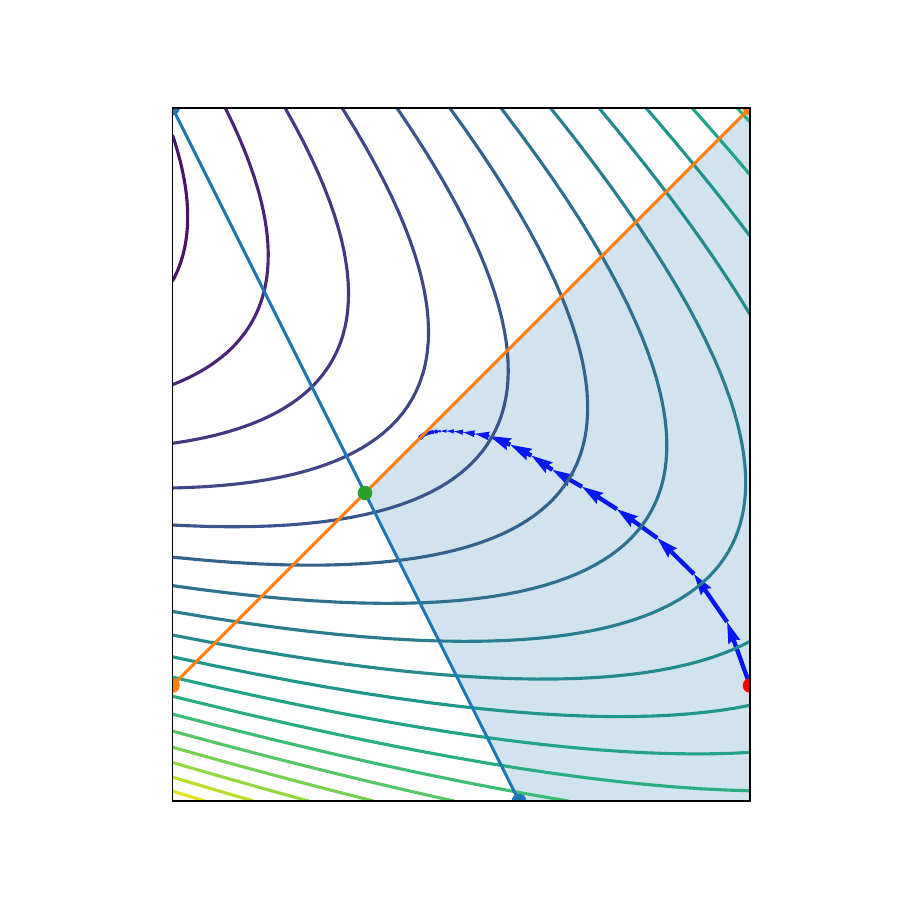}
\caption{The figure shows that the trajectory generated by Algorithm \ref{Alg:inexatAlg1} will remain inside the feasible set which is given by linear inequality constraints. The boundary of the constraint $x_1-x_2 \geq 0$ is represented by the orange line and that of $x_1+0.5x_2\geq 1$ is represented by the blue line. The red dot is the starting point of the trajectory.}
\label{fig:toy-trajectory-log-linear-constraints}
\end{figure}

In this part, we provide three problems that can be solved by Algorithm \ref{Alg:inexatAlg1}. One is a 2-D problem depicting the trajectory generated by our algorithm.  Another is a portfolio optimization problem which is more practical. The third is a partial optimal transport problem.
\paragraph{Optimization with linear inequality constraints}
We first consider a 2-D example which illustrates the behavior of our Algorithm \ref{Alg:inexatAlg1}:
\begin{equation}
    \min_{x\in \mathcal{C}\subset \R^2} f(x)+\norm[1]{x}\,\, 
\end{equation}
where $\mathcal{C}\coloneqq  \{x\in\mathbb{R}^2_+\vert x_1+0.5x_2\geq 1, x_1-x_2\geq0\}$, $f(x)\coloneqq\sum_{i=1}^M (Kx)_i - b_i\log (Kx)_i$ with  $$K=\begin{pmatrix}{1}/{2}&1\\ 1/3&2/3\\ 1&{5}/{3}\\\end{pmatrix}\,,\quad b=\begin{pmatrix}
        1\\3\\1
    \end{pmatrix}\,.$$ It is inspired by a Poisson linear regression with sparsity regularization and an inequality constraint. We apply our Algorithm \ref{Alg:inexatAlg1} to solve this problem with a Bregman divergence generated by a Legendre function $ h\coloneqq h_0 + \rho\circ A$ with
\begin{equation*}
h_0(x)=\sum_{i=1}^2-\log x_i \,,\quad
\rho(y)= \sum_{j=1}^{2} (y_j-c_j)\log (y_j-c_j)\,,
\end{equation*}
where $A=\begin{pmatrix}
    1&0.5\\1&-1
\end{pmatrix}$ and $c = \begin{pmatrix}
   1 \\0
\end{pmatrix}$. Though $f(x)$ does not have Lipshitz gradient,  $f(x)$ is $L$-relatively smooth with respect to $h(x)$ where $L=\sum_{i=\set{1,2,3}} b_i$. Thus, we set the stepsize $\lambda_k < 1/L=1/5$.
It generates a trajectory of points as shown in Figure \ref{fig:toy-trajectory-log-linear-constraints}. \textcolor{black}{Although the root-finding problem is not low dimensional, the experiment shows the behavior  of our algorithm. Since the problem in $\R^n$ has a unique minimizer $x^*$ on the boundary, $(x_k)_{k\in\N}$ generated by Algorithm \ref{Alg:inexatAlg1} (weakly) converges to $x^*$ as predicted by Theorem \ref{thm:fix-bregman-seq-conv}. Unlike classical splitting methods, our method works without Lipschitz assumption on the gradient $\nabla f$. Another framework to solve the same problem is to use an augmented Lagrangian method \cite{birgin2014practical} which can not maintain the feasibility of the iterates. Moreover, it requires either a splitting method to simplify its primal step or solving a subproblem. In contrast, our method provides a framework without assuming $L$-smoothness of the smooth part $f$ that incorporates splitting method while maintain the feasibility.}

\begin{figure}[h]
\centering
\includegraphics[width=6cm]{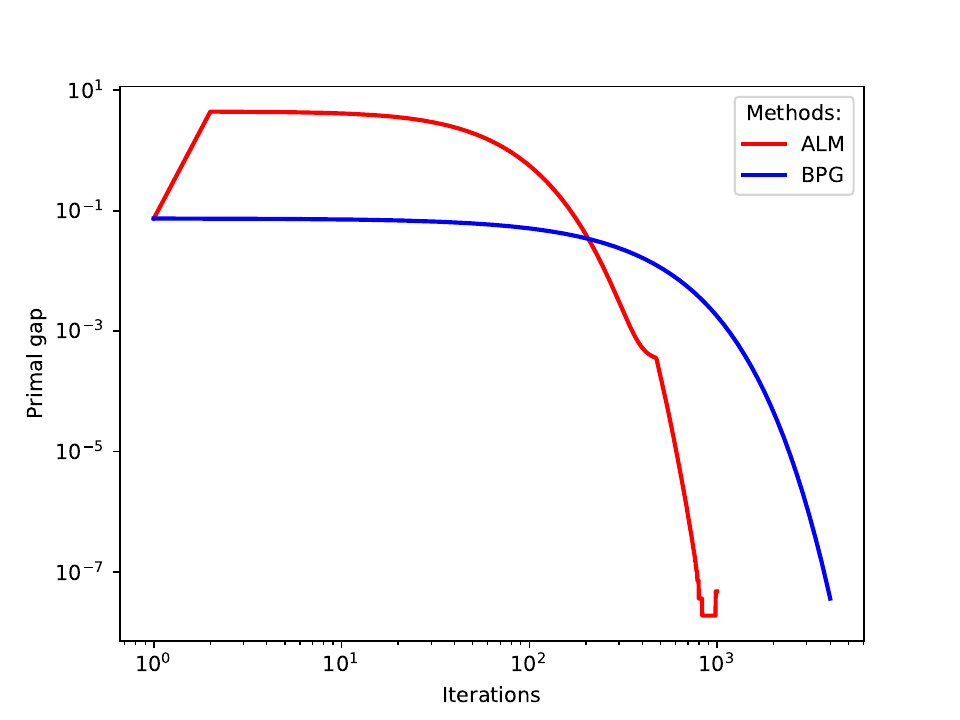}
\includegraphics[width=6cm]{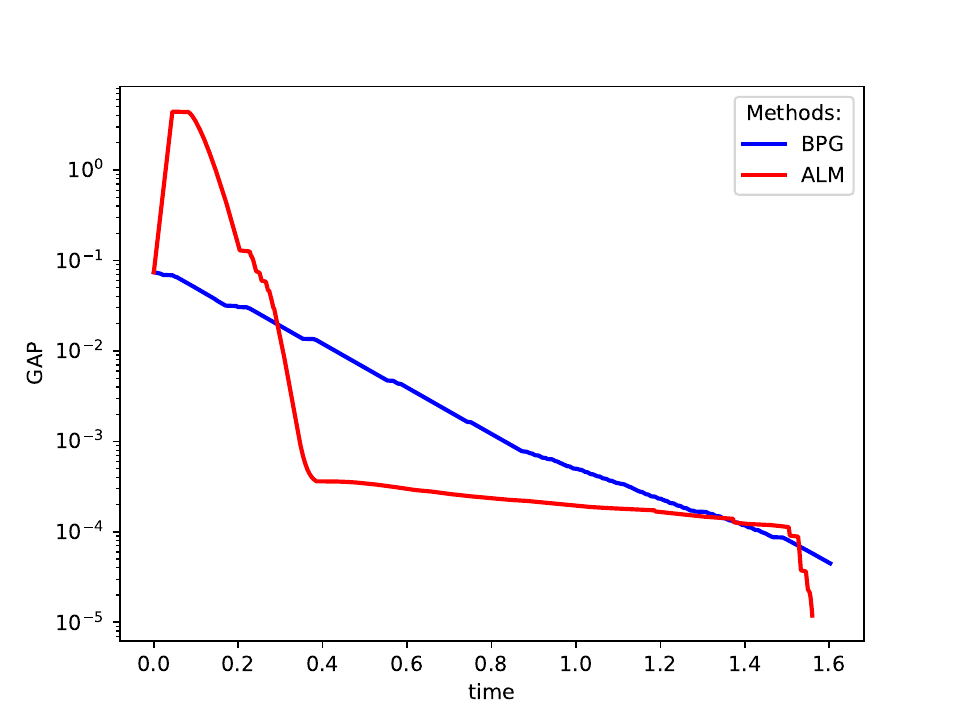}
\caption{Convergence of Algorithm \ref{Alg:inexatAlg1} and the augmented lagrangian method (ALM). Here, for Algorithm \ref{Alg:inexatAlg1}, we set $c=0.9$ and $\lambda_k\equiv \frac{1}{\norm[]{Q}}$.}
\label{fig:Portf}
\end{figure}

\paragraph{Portfolio Optimization}
We consider a portfolio optimization problem:
\begin{equation}\label{problem:Portf}
     \min_{x\in\Delta} f(x)\coloneqq \frac{1}{2}x^\top Q x\,,\quad
     \textit{s.t.}\, \mu^\top x\geq R\,,
\end{equation}
where $\mu\in\R^n$, $R\in\R_+$, $Q\in\mathcal{S}_{++}(\R^n)$ denotes the covariance matrix and $\Delta\coloneqq\set{x\in\R_+^n\vert \mathbbm{1}_n^\top x=1}$ with $\mathbbm{1}_n=(1,1,\ldots,1)\in\R^n$. In order to apply Algorithm \ref{Alg:inexatAlg1} on this problem, we propose a special Bregman divergence generated by the Legendre function $ \tilde h(x)= h(x)+\tilde\rho(x)$ where
\begin{equation}
h(x) = \sum_{i=1}^n x_i\log x_i\,,\quad\text{and}\quad \tilde \rho(x)  = (\mu^\top x -R )\log (\mu^\top x -R )\,.
\end{equation}
Since $f(x)$ is restricted on $\Delta$, $f(x)$ is $L$-relatively smooth with respect to $ h$ where $L=\norm[]{Q}$. Then, for each $k$-th iteration, the update step of $x_k$ with $\lambda = \frac{1}{L}$ is given by
\begin{equation}
\begin{cases}
   
    \ell(\beta) &= R-\mu^\top\big(\frac{x_k\exp{(-\lambda Qx_k-\beta\mu)}}{\sum_{i=1}^n x_k\exp{(-\lambda Qx_k-\beta\mu))}}\big)  +\exp(\beta+\log(\mu^\top x - R))\\
     x_{k+1}&= \frac{x_k\exp{(-\lambda Qx_k-\beta_k\mu)}}{\sum_{i=1}^n x_k\exp{(-\lambda Qx_k-\beta_k\mu))}}\,,\text{where $\beta_k$ is the root of $\ell(\beta)$.}\\
\end{cases}
\end{equation}
All operations in the above equations are element-wise. We notice that $\map{\ell(\beta)}{\R}{\R}$ is smooth and strictly monotone over $\sint \dom \ell$. Then, the root-finding problem can be solved efficiently by Newton's  method. The criterion \eqref{criteria:c1} can be simplified for constant stepsize $\lambda_{k}\equiv \lambda$ since $\frac{c\lambda_k\sigma_{k-2}}{2\lambda_{k-1}\sigma_{k-1}}\geq \frac{c(k-2)}{2(k-1)}\geq \frac{c}{4} $ when $k\geq 3$. We use a test dataset providing $Q$, $R$, $\mu$  which was created by the authors of \cite{FRANGIONI2007181}  and  published via \url{https://commalab.di.unipi.it/datasets/mv/}). Figure \ref{fig:Portf} represents the convergence of primal gaps against the number of iterations. The optimal value of the objective function in problem \ref{problem:Portf} is estimated by running our algorithm for 3000 times. The primal gap is the absolute value of the  difference between the objective value at each iteration and the optimal value. As expected by Theorem \ref{thm:conv-of-value-fixed-bregman-pp}, our method can achieve an $O(1/k)$ convergence rate. At the initial iteration, the value of the objective function drops dramatically. This is due to the `projection' (Bregman proximal mapping) onto the simplex $\Delta$. One may doubt the efficiency of solving the root-finding problem in each iteration. So, we collect the numbers of inner iterations required for the root-finding in Table \ref{tab:error-root} as well as corresponding absolute values of $\ell(\beta)$ functions for the first 8 iterations. We also use an special strategy: when solving the root-finding problem at the $k+1$-th iteration, we initialize $\beta$ by $\beta_k$ calculated from the previous iteration. After 7 iterations the number of inner loops for solving root-finding problem is always $1$. Due to the initialization strategy above, if the number of inner loops remains $1$ for the $k+1$-th iteration, then  $\beta_{k+1}=\beta_k$ if for $k+1$. Because we have three criteria to stop root-finding earlier while guaranting  convergence. As shown by the second and the third iterations, lagger errors from root-finding are tolerable. This shows our Algorithm \ref{Alg:inexatAlg1} is practical. 

\begin{figure}[H]
      \centering
	   \begin{subfigure}{0.45\linewidth}
		\includegraphics[width=\linewidth]{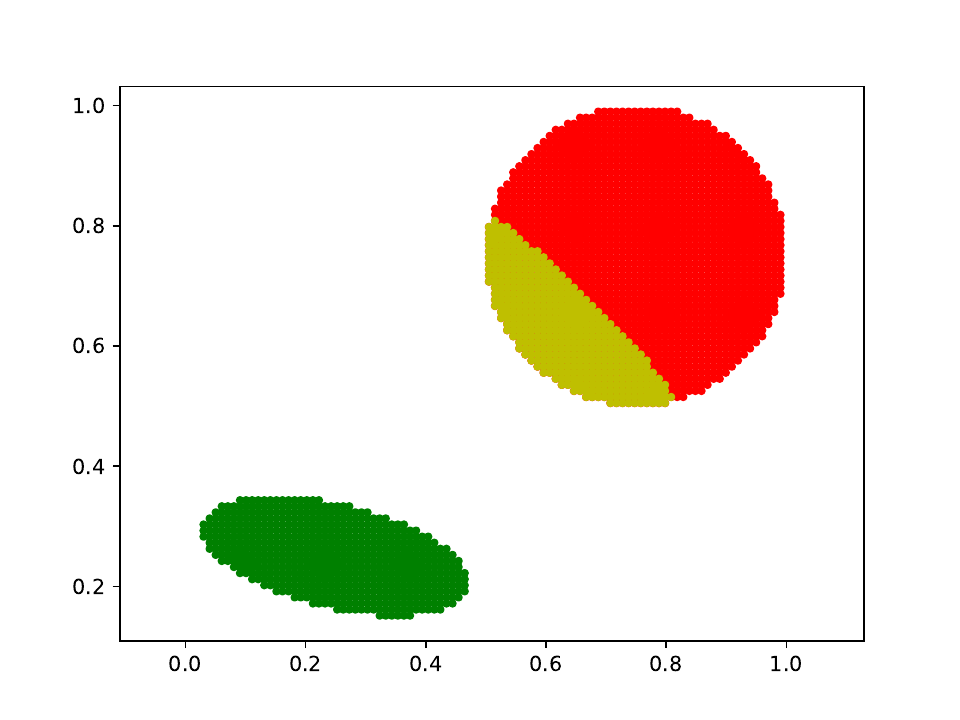}
		\caption{$m=1917$ and $n=612$}
		\label{fig:OTsubfig1}
	   \end{subfigure}
	   \begin{subfigure}{0.45\linewidth}
		\includegraphics[width=\linewidth]{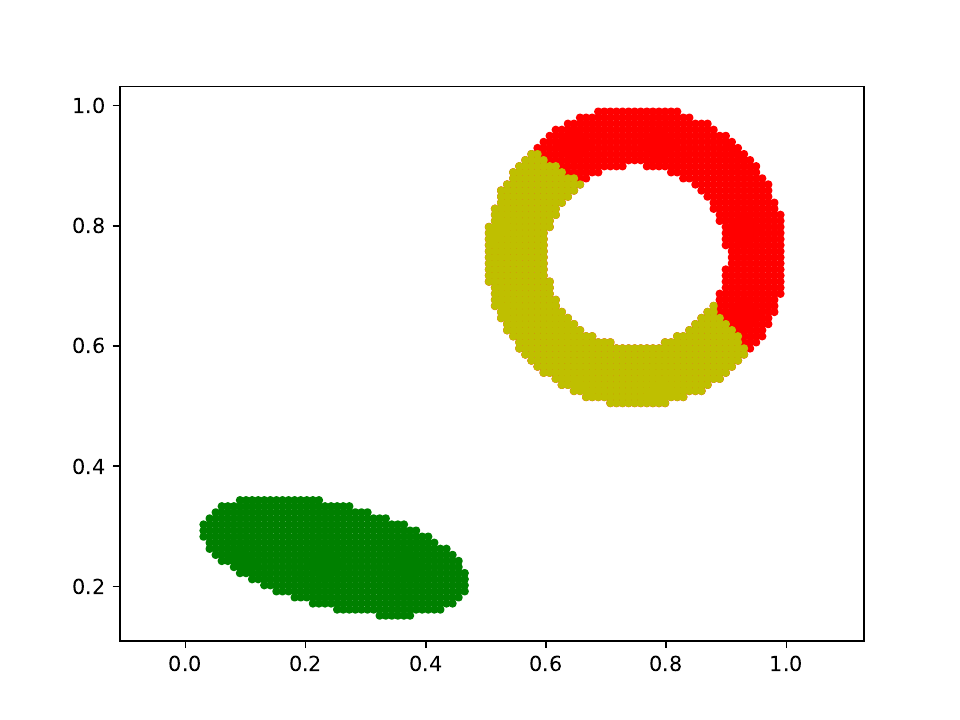}
		\caption{$m=1228$ and $n=612$}
		\label{fig:subfig2}
	    \end{subfigure}
	\vfill
	     \begin{subfigure}{0.45\linewidth}
		 \includegraphics[width=\linewidth]{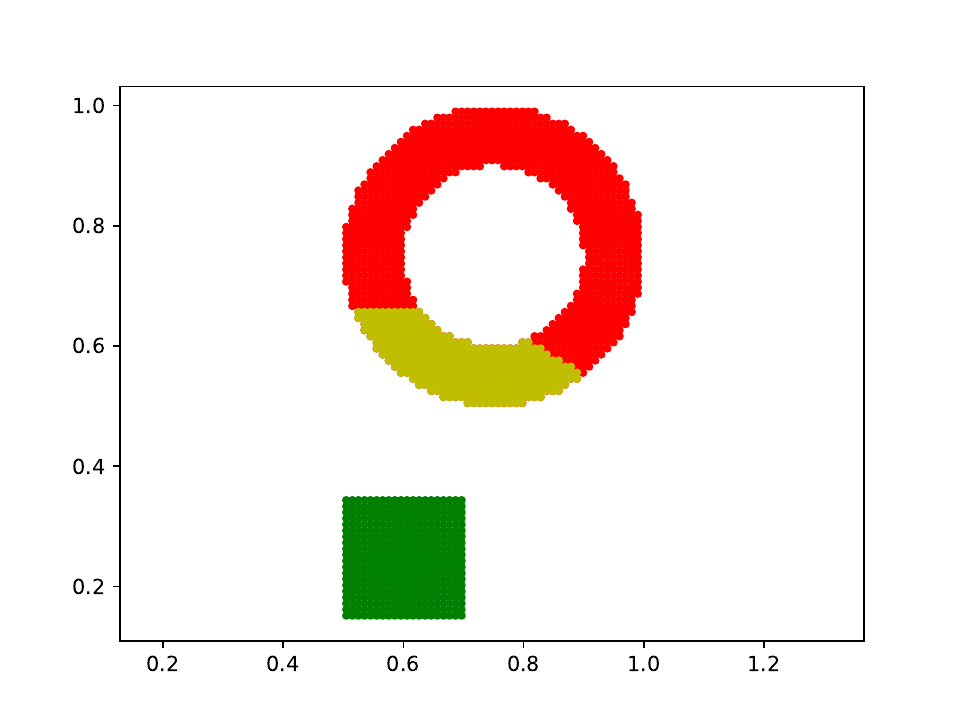}
		 \caption{$m=1228$ and $n=400$}
		 \label{fig:subfig3}
	      \end{subfigure}
	       \begin{subfigure}{0.45\linewidth}
		  \includegraphics[width=\linewidth]{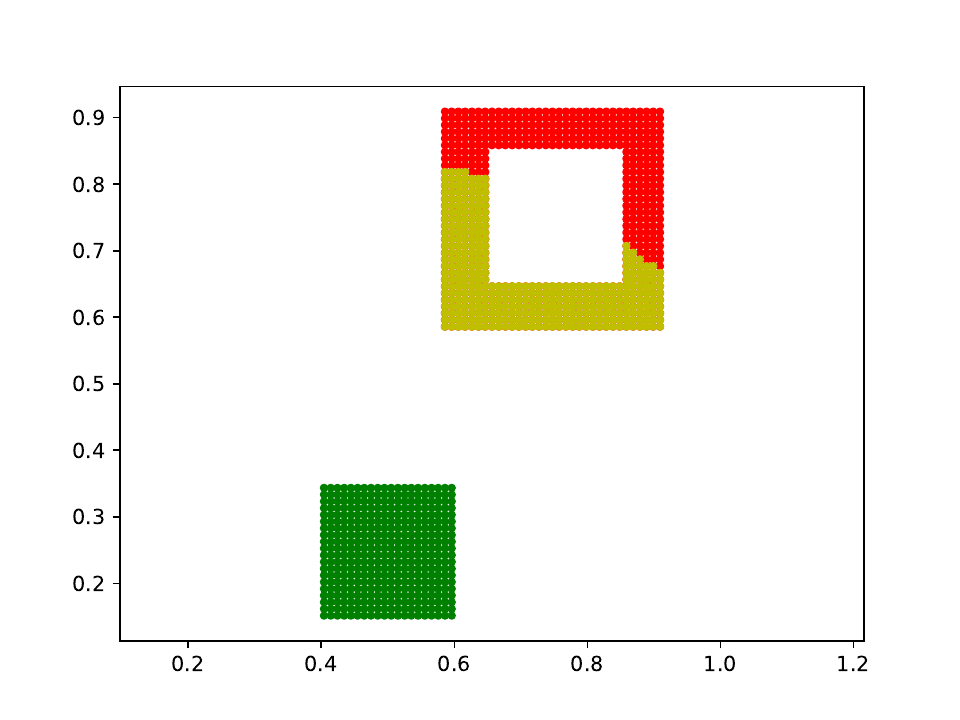}
		  \caption{$m=689$ and $n=400$}
		  \label{fig:subfig4}
	       \end{subfigure}
	\caption{The green region represents the distribution of $p\in\R^n$ and the union of the red region and the yellow region represents $q\in\R^m$. The yellow region is the `active' region to which the mass has been transported from source distribution $p$.}
	\label{fig:OT}
\end{figure}

\textcolor{black}{There are several potential methods to solve the same problem. One is the well-known augmented Lagrangian method (ALM),  whose the trajectory approaches the feasibility asymptotically \cite{birgin2014practical}. However, the sequence of points generated by our Algorithm \ref{Alg:inexatAlg1} always remains feasible. Another method is the so called interior point method which requires solving a subproblem in the same dimension as the original problem, namely, $n$-dimension, while our method requires solely a one-dimensional subproblem allowing errors. In the following figures, we compare the performance of Algorithm~\ref{Alg:inexatAlg1} and ALM. In ALM, the update step for the primal variable is $x_{k+1} = \argmin_{\Delta} f(x)+y_k(\mu^\top x-R)$ with dual variable $y_k$, which does not have a closed form. So, an accuracy of 1e-8 is used for solving the primal update step.}
From Figure~\ref{fig:Portf}, we observe that during the first few iterates, our method converges faster.  The convergence against time shows that our method is not worse than ALM. In some practical problem, feasibility is necessary. For example, the objective function is sometimes only defined on the feasible set e.g. $\log (x)$ is defined on $\R_{++}$. In order to maintain feasibility, the projected gradient method is often used as well. However, it is costly to evaluate the projection with respect to the Euclidean norm onto the intersection of a unit simplex and halfspaces defined by linear inequality constraints.
\begin{table}[H]
\begin{tabular}{|l|l|l|l|l|l|l|l|l|}
\hline
Iterations             & 1        & 2       & 3       & 4       & 5       & 6        & 7       & 8        \\ \hline
Inner loops            & 7       & 2       & 2     & 2       & 2       & 2        & 2       & 2        \\ \hline
$\vert \ell(\beta)\vert$ & 1.25e-13 &1.101e-13 & 1.09e-13 & 1.08e-13 & 1.073e-13&1.06e-13 & 1.06e-13 & 1.05e-13 \\ \hline
\end{tabular}
\caption{This table shows the number of inner loops required to solve the root-finding problem.}
\label{tab:error-root}
\end{table}
\paragraph{Unbalanced Optimal Transport}
In this experiment, we consider a partial optimal transport problem which is constrained by inequalities. In this problem, we are given two marginals $(p,q)\in\R_+^n\times \R_+^m$ which may have different mass, namely $\sum_{i=1}^n p_i\leq \sum_{j=1}^m q_j$. For simplicity, we introduce the notation $\1_N\coloneqq (1,\ldots,1)^\top\in\R^N$ for $N\in\set{m,n}$. The optimization reads:
\begin{equation}\label{problem:POT}
\begin{split}
        &\min_{X\in\mathcal{C}} \scal{C}{X}\,,\\
        &\text{where $\mathcal{C}\coloneqq\set{X\in \R^{m \times n}_{+}\vert X^\top\mathbbm{1}_m=p, X \mathbbm{1}_n\leq q}$.}
\end{split}    
\end{equation}
The authors of \cite{benamou2015iterative} proposed to use iterative Bregman projection to solve an entropy regularized problem:
\begin{equation}
    \begin{split}
        &\min_{X\in\mathcal{C}} \scal{C}{X}-\epsilon H(X) \,,\\
        &\text{where  $\epsilon>0$ and $H(X)\coloneqq - \sum_{i=1}^m\sum_{j=1}^n X_{ij}(\log X_{ij}-1)$.}
\end{split}  
\end{equation}
However, this iterative method generates transport plans $(X_k)_{k\in\N}$ satisfying 
constraints asymptotically. By our method, we can directly solve problem \eqref{problem:POT} and guarantee that for each iteration, $X_k$ remains inside the feasible set.
We apply our Algorithm \ref{Alg:inexatAlg1} with a Bregman divergence generated by a Legendre function $ \tilde h\coloneqq h + \tilde \rho$ with 
\begin{equation}\label{def:LegendreforOT}
        h(X) = \sum_{i=1}^m\sum_{j=1}^nX_{ij}\log X_{ij}\,,\quad \rho(y) = \sum_{s=1}^m (y_s +q_s) \log (y_s+q_s)\,, \quad \tilde \rho(X) = \rho( -X\mathbbm{1}_n)\,.
\end{equation}
Let $g(X) = i_{\set{X\vert X^\top\1_m=p}}$ and $f(X) = \scal{C}{X}$, $\map{A}{\R^{m\times n}}{\R^m},X\mapsto -X\mathbbm{1}_n$ and $\map{A^\top }{\R^m}{\R^{m\times n}},\beta\mapsto\beta\1_n^\top$ be the adjoint of $A$.
According to our Bregman proximal calculus in Theorem~\ref{thm:Bregman proximal calculus}, we obtain the corresponding root-finding problem $\ell(\beta)=0$ at $X_k$:
\begin{equation}
    \ell(\beta) = -q + \big((\lambda\partial g + \nabla h)^{-1}(\nabla h(X_k)-\lambda C + \beta\1^\top_n)\big)\1_n + \exp(\beta+\log(q- X_k\1_n))\,,
\end{equation}
and the next iterate $X_{k+1}$ can be evaluated by the following formula:
\begin{equation}
    X_{k+1} =(\lambda\partial g + \nabla h)^{-1}(\nabla h(X_k)-\lambda C + \hat \beta_k\1^\top_n)\,,
\end{equation}
where $\hat \beta_k$ satisfies $\ell(\hat \beta_k)=0$.
This formula has a closed form:
\begin{equation}
\begin{cases}
    \gamma_k & = X_k\exp(-\lambda C + \hat \beta_k\1^\top_n)\,,\\
    X_{k+1} &= \gamma_k \diag(\frac{p}{\gamma_k^\top\1_m})\\
\end{cases}
\end{equation}
Here, $\frac{p}{\gamma_k^\top\1_m}$ is computed elementwise. The root-finding problem can be solved approximately but efficiently by the semi-smooth Newton method (see Algorithm \ref{Alg:Semismooth}). We use the examples from \cite{benamou2015iterative} with $p=0.01*\1^\top\in\R^n$, $q=0.008*\1^\top \in \R^m$ (see Figure \ref{fig:OT}). Finally, by solving the problem \eqref{problem:POT}, we will have a transport plan $X$ with one marginal satisfying $X^\top\1 = p$ and the other satisfying $q^\prime =X\1 \leq q$ point-wise. In Figure \ref{fig:OT}, the yellow region is called the `active' region which represents the main part of the mass transported from source distribution $p$ and depicts the area where $q^\prime_i \geq 0.0079$ for $i=1,2,\ldots,m$. 

If $\hat \beta_k$ is computed exactly, though in practice it is true only in special cases, we can retrieve the update step of the classic Bregman proximal gradient method in Algorithm~\ref{Alg:oldalg} with $ \tilde h$ defined by \eqref{def:LegendreforOT}:
\begin{equation}\label{eq:bregOT}
\begin{split}
     X_{k+1} &= (\lambda \partial g + \nabla  \tilde h)^{-1}(\nabla  \tilde h(X_k) -\lambda C)\\
     &=\argmin_{\set{X\vert X\1\leq q\,\text{and}\ X^\top\1_m=p }} \scal{C}{X} + \frac{1}{\lambda}D_{ \tilde h}(X,X_k)\,.\\
\end{split}
\end{equation}

\subsection{Application 2: a variable Bregman proximal gradient method}
Another possible application of Bregman proximal calculus is  the variable Bregman proximal gradient method with respect to a sequence of Legendre functions $\seq[k\in\N]{h_k}$.

In this section, we consider solving a composite problem:
\begin{equation}\label{problem2}\tag{$\mathcal P_2$}
    \min_{\mathcal C\subset \R^n} \Phi(x)\coloneqq g(x) + f(x)\,,
\end{equation}
where the following assumptions hold true:
\begin{enumerate}
\item $\mathcal{C}\textcolor{black}{=}\overline{\dom h_0}$ and $\dom g\cap \sint \dom h_0\neq \emptyset$;
    \item $g$ and $f$ belong to $\Gamma_0(\R^n)$;
    \item $h_0\in\mathrm{Leg}(\R^n)$;
    \item $f$ is differentiable on $\sint\dom h
    _0$;
    \item $f$ is $L$-relatively smooth w.r.t to  $h_0$;
    \item $\Phi+i_{\mathcal C}$ is coercive and $g+h_0$ is supercoercive.
\end{enumerate} 
It is common to solve this composite problem by the forward-backward splitting method, when $f$ is $L$-smooth. For relatively smooth $f$, it can be solved by the Bregman proximal gradient method. Here, we develop a variable variant with Bregman divergences generated by a sequence $(h_k)_{k\in\N}\subset \mathrm{Leg}(\R^n)$, under the following assumption.
\begin{assum}\label{assum:var-bg-distance}
\begin{enumerate}
    \item[(1)] There exists $h_0\in\Leg(\R^n)$ such that $f$ is $L$-relatively smooth with respect to $h_0$. 
    \item[(2)] There exists a sequence of $\{h_k
   \}_{k\in\N}\subset\mathrm{Leg}(\R^n)$ and a sequence $\{\alpha_k\}_{k\in\N}\subset\R_+$ such that  $\sum_{k=1}^\infty \alpha_k =+\infty $
    and the sequence $(h_k)_{k\in\N}\subset\mathrm{Leg}(\R^n)$ satisfies $h_k\in\mathcal{P}_{\alpha_k}(h_0)$.
\end{enumerate}
\end{assum}
We first state a generic variable Bregman proximal gradient method based on backtracking line search (see Algorithm~\ref{Alg:var-bpg}). The variable Bregman divergence is later instantiated as a composition of a quasi-Newton metric and a Bregman divergence. However, due to more complicated evaluation of the Bregman proximal mapping, we propose Algorithm~\ref{Alg:inexatAlg2} with  error tolerance. The errors are from the root-finding problem. The convergence in function value is also obtained for Algorithm~\ref{Alg:inexatAlg2}. 

\begin{algorithm}[H]
\caption{Variable Bregman proximal gradient method}\label{Alg:var-bpg}
\begin{algorithmic}
\Require $N \geq 0$, $x_0\in \sint\dom h_0$, $\gamma\in(0,1)$, $\mu\in(0,1)$, $\bar \lambda>0$, $h\in\mathrm{Leg}(\R^n)$
\State \textbf{Update for $k = 0,\cdots,N$}:
\begin{enumerate}
    \item[1.]  Generate $h_k$ satisfying Assumption~\ref{assum:var-bg-distance}.
    \item[2.]  Compute $x_{k+1}= (\lambda_k\partial g+ \nabla h_k)^{-1}(\nabla h_k(x_k) -\lambda_k\nabla f(x_k))$ with the smallest $i$ such that $\lambda_k=\mu^i\bar \lambda$ satisfies
    \begin{equation}\tag{BT}\label{bk-conditon}
        f(x_{k+1})  \leq f(x_k) + \scal{\nabla f(x_k)}{x_{k+1}-x_k} + \frac{\gamma}{\lambda_k} D_{h_k} (x_{k+1},x_{k})\,.
    \end{equation}
\end{enumerate}
\State \textbf{End}
\end{algorithmic}
\end{algorithm}

\begin{lemma}\label{lemma:sigmatoinf}
    If Assumption \ref{assum:var-bg-distance} holds true, then there exists some $\lambda_k$ such that  \eqref{bk-conditon} is satisfied and the following inequality is met: $$\lambda_k\geq \min\set{\bar\lambda,\frac{\mu\gamma\alpha_k}{L}}\,.$$
\end{lemma}
\begin{proof}
    Since Assumption \ref{assum:var-bg-distance} (i) and (ii) hold true, we have 
    \begin{equation}
    \begin{split}
        f(x_{k+1}) &\leq f(x_k) + \scal{\nabla f(x_k)}{x_{k+1}-x_k} + L D_{h_0} (x_{k+1},x_{k})\\&\leq  f(x_k) + \scal{\nabla f(x_k)}{x_{k+1}-x_k} + \frac{L}{\alpha_k} D_{h_k} (x_{k+1},x_{k})\\
        &\leq  f(x_k) + \scal{\nabla f(x_k)}{x_{k+1}-x_k} + \frac{L}{\gamma\alpha_k} D_{h_k} (x_{k+1},x_{k})\,.\\
    \end{split}
    \end{equation}
        Then for any $\lambda_k<\frac{\gamma \alpha_k}{L}$, $ f(x_{k+1}) \leq f(x_k) + \scal{\nabla f(x)}{x_{k+1}-x_k} + \frac{1}{\lambda_k} D_{h_0} (x_{k+1},x_{k}) $. Assume that $i\in\N$ is the largest one s.t. $\mu^i\bar \lambda$ does not satisfy \eqref{bk-conditon}. Then $\lambda_k=\mu^{i+1}\bar \lambda \geq\frac{\mu\gamma\alpha_k}{L}$. Otherwise, $\bar\lambda$ satisfies \eqref{bk-conditon} immediately and not backtracking steps are required.
\end{proof}
\begin{remark}
    If there exists $\alpha>0$ s.t. $\alpha_k\geq \alpha$, $\lambda_k$ can be set as a constant $\min\set{\bar\lambda,\frac{\mu\gamma\alpha_k}{L}}$. 
\end{remark}

Let $m=1$. We consider a sequence of variable Legendre functions $h_k(x) = h_0(x) + \frac{P}{2}\norm[]{x}^2 +\mathrm{s} \tfrac{1}{2}\norm[\mathcal Y]{U_k^*x}^2$ where $h_0$ is a Legendre function, $P\in\R_+$ and $\map{U_k}{\mathcal Y}{\R^n}$ denotes the low-rank perturbation with $\mathrm{s}\in\set{1,-1}$. Then, $\map{U_k^*}{\R^n}{\mathcal Y}$ is the adjoint operator of $U_k$ since $\mathcal Y=\R$ and $\R^n=\R^n $. We denote $h_0(x)+\frac{P}{2}\norm[]{x}^2$ as $h(x)$ and $\frac{1}{2}\norm[Y]{U^*_kx}^2$ as $\tilde\rho_k(x)$. 
{When $X$ is a Hilbert space,} the variable metric is generated via 0SR1 method.  Let $s_k = x_{k+1} - x_{k}$, $y_k = \nabla f(x_{k+1}) - \nabla f(x_{k})\in \R^n$.
    Choose $P\in \R_{++}$ where $\R_{++}$ denotes positive real numbers. We identify $s_k$ and the mapping $x\to \scal{s_k}{x}$ for $x\in \R^n$ where $\scal{\cdot}{\cdot}$ denotes the inner product on $\R^n$. \textcolor{black}{If $\scal{y_k - P s_k}{s_k}= 0$, we skip the update of $U_k$.} \textcolor{black}{If $\scal{y_k - P s_k}{s_k}\neq 0$}, we compute:
\begin{equation}\label{Alg:0SR1metric}
      \textcolor{black}{\hat{u}_k} = (y_k-Ps_k)/\sqrt{|\scal{y_k - P s_k}{s_k}|}\,,
\end{equation}
and $\map{U_k^*}{\R^n}{\R},\ x\to \scal{u_k}{x}$ where $u_k=\sqrt{\gamma_k}\hat u_k$ with $\gamma_k>0$ such that for all $x\neq 0$, $\frac{P}{2}\norm[]{x}^2+\frac{\mathrm{s}}{2}\norm[Y]{U_k^*x}^2>0$. Thus, the variable Bregman divergence is generated by 
\begin{equation}\label{def:hk}
     h_k =\underbrace{h_0(x) + \frac{P}{2}\norm[]{x}^2}_{=:h}+\frac{\mathrm{s}}{2}\norm[\mathcal Y]{U_k^*x}^2\,,
\end{equation}
where $s=\mathrm{sign}(\scal{y_k-Ps_k}{s_k})$.
Based on the notations above, we instantiate Algorithm~\ref{Alg:var-bpg} as an inexact quasi-Newton variable BPG (Algorithm~\ref{Alg:inexatAlg2}). `Inexact' refers to the errors in Algorithm~\ref{Alg:inexatAlg2}, which are controlled by checking two criteria \eqref{crit:D1} and \eqref{crit:D2}. However, \eqref{crit:D1} and \eqref{crit:D2} are stated after Algorithm~\ref{Alg:inexatAlg2} since they are technical and could be clarified more easily after presenting the Algorithm.
\begin{algorithm}[H]
\caption{Inexact quasi-Newton variable Bregman proximal gradient method}\label{Alg:inexatAlg2}
\begin{algorithmic}

\Require $N \geq 0$, $x_0\in \mathcal C$, $\gamma\in(0,1)$, $\mu\in(0,1)$, $\bar \lambda>0$, $h_0\in\mathrm{Leg}(\R^n)$
\State \textbf{Update for $k = 0,\cdots,N$}:
\begin{enumerate}
    \item[1.] Generate $h_k$ and the sign $s\in\set{-1,1}$ according to the quasi-Newton framework (see \eqref{def:hk}) with $h_0$ for $k\geq 1$.
    \item[2.] Compute $x_{k+1}= (\lambda_k \partial g+ \nabla h)^{-1}(\nabla h(x_k) -\lambda_k\nabla f(x_k)- sU_k\beta_k)$ with the smallest $i$ such that $\lambda_k=\mu^i\bar \lambda$ satisfies
    \begin{equation}\tag{BT}\label{bk-conditonhk}
        f(x_{k+1})  \leq f(x_k) + \scal{\nabla f(x_k)}{x_{k+1}-x_k} + \frac{\gamma}{\lambda_k} D_{h_k} (x_{k+1},x_{k})\,,
    \end{equation}
    where $\beta_k$ inexactly solves the root-finding problem: $\ell_k(\beta)=0$ such that \eqref{crit:D1} and \eqref{crit:D2} are satisfied.
\end{enumerate}
\State \textbf{End}
\end{algorithmic}
\end{algorithm}
According to Theorem \ref{thm:Bregman proximal calculus}, the root-finding problem in Algorithm \ref{Alg:inexatAlg2} is formulated as follows:
\begin{equation}\label{ineq:root-finding-varbregman}
    \ell_k(\beta)\coloneqq - U_k^*(\lambda_k\partial g +\nabla h)^{-1}(\nabla h(x_k)-\lambda_k\nabla f(x_k) -\mathrm{s} U_k\beta) + \beta + U_k^*x_k\,.
\end{equation}
Here, $\map{\ell}{\R}{\R}$ is a low dimensional mapping. We employ the semi-smooth Newton method on this problem if $\ell$ is semi-smooth. Since the root-finding problem is in general not solved exactly, we need to guarantee the convergence of the algorithm under errors. As in the previous section, we provide two criteria to circumvent this issue. 
We denote $E_k=\beta_k-(U_k^*\tilde x_{k+1}-U_k^*x_k)$ and $\tilde x_{k+1}=(\lambda_k\partial g +\nabla h)^{-1}(\nabla h(x_k)-\lambda_k\nabla f(x_k)-\mathrm{s}U_k\beta_k)$. The subproblem must be solved until the following criteria are satisfied:
\begin{equation}\tag{D1} \label{crit:D1}
    \begin{split}
        &\vert\scal{U_k E_k}{x_k-\tilde x_{k+1}}\vert\leq \frac{c}{2} D_{h_k}(x_{k},\tilde x_{k+1})\,,\ \text{for some $c\in(0,1)$}\,;\\
    \end{split}
\end{equation}
\begin{equation}\tag{D2}\label{crit:D2}
    \norm[]{U_kE_k}\leq D_{h_{k-1}}(x_{k-1},x_{k})\,.
\end{equation}

If $\beta_k$ solves the subproblem with criteria \eqref{crit:D1} and \eqref{crit:D2} satisfied, then $x_{k+1}=\tilde x_{k+1}$. 

\begin{remark}
    \eqref{crit:D1} and \eqref{crit:D2} require the evaluation of $\tilde x_{k+1}$ for each $\beta_k$. However, since we employ the semi-smooth Newton method (see Section~\ref{section:rootfinding}, the evaluation of $\tilde x_{k+1}$ is already executed when evaluating $\ell_k(\beta_k^{(i)})$ for $i=1,2,\ldots$) Thus, checking two criteria above does not require additional evaluation.
\end{remark}
\begin{remark}
    If $\beta_k$ solves the root-finding problem accurately, i.e. $\ell_k(\beta)=0$, we deduce that $E_k=0$ by the definition of $\ell_k(\beta)$ and $E_k$.
\end{remark}
Before proving the convergence, we need several inequalities as tools.
\begin{lemma}\label{lemma:f-LDhk}
Let $\seq[k\in\N]{x_k}$ be the sequence generated by Algorithm \ref{Alg:inexatAlg2}. For any $u\in \dom h $, we have
\begin{equation}\label{ineq:f-LDhk}
    f(x_{k+1}) - f(u) -\scal{\nabla f(x_k)}{x_{k+1}-u}\leq \frac{\gamma}{\lambda_k}D_{h_k}(x_{k+1},x_k)\,.
\end{equation}
\end{lemma}
\begin{proof}
Backtracking condition \eqref{bk-conditonhk} says that
\begin{equation}
    f(x_{k+1}) - f(x_k) -\scal{\nabla f(x_k)}{x_{k+1}-x_k}\leq \frac{\gamma}{\lambda_k}D_{h_k}(x_{k+1},x_k)\,.
\end{equation}
By the convexity of $f$, for any $u\in\dom h$, we have 
\begin{equation}
    f(x_k) - f(u) - \scal{\nabla f(x_k)}{x_{k}-u}\leq 0\,.
\end{equation}
Adding the above inequalities together, we can draw the conclusion.
\end{proof}
We derive two different types of descent inequalities with error term $E_k$.
\begin{lemma}\label{lemma:inexact-descent-ineq} Let Assumption \ref{assum:var-bg-distance} hold true. Let \eqref{crit:D1} and \eqref{crit:D2} be satisfied. Let $\seq[k\in\N]{x_k}$ be the sequence generated by Algorithm \ref{Alg:inexatAlg2}.  Then, for any $u\in\dom h$, 
    \begin{enumerate}
        \item[]
        \begin{equation}\label{ineq:phi-phi-leqr-nabla-h_k2}
        \begin{split}
            \lambda_k(\Phi(x_{k+1})-\Phi(u))&\leq D_{h}(u,x_k)-D_{h}(u,x_{k+1})-D_h(x_\kp,x_k) + \gamma D_{h_k}(x_{k+1},x_k)\\
            &+s\scal{ \nabla\tilde\rho_k(x_{k+1})-\nabla \tilde\rho_k(x_k)}{u-x_{k+1}} + \vert\scal{U_k E_k}{u- x_{k+1}}\vert\,,\\
        \end{split}
        \end{equation}
        \item[] and
        \begin{equation}
        \begin{split}
            \lambda_k(\Phi(x_{k+1})-\Phi(u))&\leq D_{h_k}(u,x_k)-D_{h_k}(u,x_{k+1})-(1-\gamma)D_{h_{k}}(x_{k+1},x_k)\\
            &+\vert\scal{U_k E_k}{u- x_{k+1}}\vert\,.\\
        \end{split}
        \end{equation}
    \end{enumerate}
\end{lemma}
\begin{proof}
From
    \begin{equation*}
    x_\kp = (\lambda_k \partial g + \nabla h)^{-1}(\nabla h(x_k) -\lambda_k \nabla f(x_k) - sU_k \beta_k)\,,
    \end{equation*}
    we can deduce that:
    \begin{equation*}
        0\in \lambda_k\partial g(x_\kp) + \lambda_k \nabla f(x_k) + \nabla h(x_\kp) -\nabla h(x_k) +sU_k\beta_k\,.
    \end{equation*}
    Since $ g$ is convex, we obtain:
    for any given $u\in \dom h$, 
    \begin{equation}\label{ineq:descent-phi-Dh}
    \begin{split}
         &\lambda_k g(x_{k+1})-\lambda_k g(u)\\ &\leq \scal{ -\nabla h(x_{k}) + \nabla h(x_{k+1}) + sU_k\beta_k +\lambda_k\nabla f(x_k) }{u-x_{k+1}}\\
         & =\scal{ -\nabla h(x_{k}) + \nabla h(x_{k+1}) + s(\nabla \tilde \rho_k(x_\kp) - \nabla \tilde \rho_k(x_k)) +sU_kE_k +\lambda_k\nabla f(x_k) }{u-x_{k+1}}\\
          & =\scal{ -\nabla h(x_{k}) + \nabla h(x_{k+1}) + s(\nabla \tilde \rho_k(x_\kp) - \nabla \tilde \rho_k(x_k)) +sU_kE_k }{u-x_{k+1}}\\&+\scal{\lambda_k\nabla f(x_k)}{u-x_{k+1}}\,.\\
           &\leq D_{h}(u,x_k) - D_{h}(u,x_{k+1}) -  D_{h}(x_{k+1},x_k)+s\scal{ \nabla \tilde \rho_k(x_\kp) - \nabla \tilde \rho_k(x_k)  }{u-x_{k+1}}\\&+\scal{\lambda_k\nabla f(x_k)}{u-x_{k+1}}+\vert\scal{U_kE_k}{u-x_{k+1}}\vert\,.\\
    \end{split}
    \end{equation}
    According to Lemma \ref{lemma:f-LDhk} and \eqref{ineq:descent-phi-Dh}, we obtain the first result. The second inequality is obtained by three points equality.
\end{proof}
For the convergence under variable Bregman divergence, the following assumption is commonly required for convergence (see \cite{van2016variable}).
\begin{assum}\label{assum:var-bg-growth}
The sequence $(h_k)_{k\in\N}\subset\mathcal{F}(h_0)$ for some $h_0\in\mathrm{Leg}(\R^n)$ satisfies the condition that
$\exists \seq[k\in\N]{\epsilon_k}$ and $ \seq[k\in\N]{\eta_k}\in\ell_{+}^1(\N)$, s.t., ${\frac{\epsilon_k}{2}\norm[]{\cdot}^2}+(1+\eta_k)h_k\succeq h_{k+1}$ for any $k\geq 1$.
\end{assum}
We note that $h_k$ defined in \eqref{def:hk} meets Assumption~\ref{assum:var-bg-distance} automatically with $\alpha_k\equiv 1$.
In the following lemma, we provide conditions under which $h_k$ defined in \eqref{def:hk} meets Assumption~\ref{assum:var-bg-growth}. 
\begin{lemma}
     Let $P\in\R_{++}$. Let $(\eta_k)_{k\in\N}\in\ell_+^1(\N)$. 
    \begin{enumerate}
        \item[(i)] Case $\mathrm{s}=1$: take $\gamma_k=\frac{\eta_k\kappa P}{\norm[]{\hat u_k}^2}$ and assume that $(\eta_k)_{k\in\N}$ is non-increasing and $\sup_{k \in \N} \eta_k \leq \frac{1-2\kappa}{\kappa}$ where $\kappa\in (0,\frac{1}{2})$. Then $h_k$ satisfies Assumption~\ref{assum:var-bg-growth}.
        \item[(ii)] Case $\mathrm{s}=-1$: take $\gamma_k=\frac{\eta_k\kappa P}{\norm[]{\hat u_k}^2}$, where $\kappa \in (0,1)$, and assume that $\sup_{k \in \N} \eta_k \leq 1/\kappa-1$.  Then $h_k$ satisfies Assumption~\ref{assum:var-bg-growth}.
    \end{enumerate}
\end{lemma}
\begin{proof}
\begin{enumerate}
    \item[(i)] For arbitrary $x, y \in \R^n$, 
    \begin{equation}
    \begin{split}
        &(1+\eta_k)D_{h_k}(x,y)-D_{h_\kp}(x,y)\\&\geq\eta_kD_h(x,y) - (1+\eta_k)\gamma_k\norm[]{\hat u_k^*(x-y)}^2- \gamma_\kp\norm[]{\hat u_\kp^*(x-y)}^2\\
        &\geq \frac{\eta_kP}{2}\norm[]{x-y}^2-\frac{P}{2}(1+\eta_k)\eta_k\kappa \norm[]{x-y}^2- \frac{\eta_\kp \kappa P}{2}\norm[]{x-y}^2\\
        &\geq \frac{P}{2}(\eta_k-(1+\eta_k)\kappa  \eta_k - \kappa \eta_\kp )\norm[]{x-y}^2 \\
        &\geq 0\,.
    \end{split}
    \end{equation}
    \item[(ii)] For arbitrary $x, y \in \R^n$, 
    \begin{equation}
    \begin{split}
        &(1+\eta_k)D_{h_k}(x,y)-D_{h_\kp}(x,y)\\&\geq\eta_kD_h(x,y) - (1+\eta_k)\gamma_k\norm[]{\hat u_k^*(x-y)}^2+\gamma_\kp\norm[]{\hat u_\kp^*(x-y)}^2\\
        &\geq \frac{\eta_kP}{2}\norm[]{x-y}^2-\frac{P}{2}(1+\eta_k)\eta_k\kappa \norm[]{x-y}^2\\
        &\geq \frac{P}{2}(\eta_k-(1+\eta_k)\kappa  \eta_k)\norm[]{x-y}^2 \\
        &\geq 0\,.
    \end{split}
    \end{equation}
\end{enumerate}
\end{proof}

\begin{theorem}[Convergence of the function value]\label{thm:conv_under_growth_control}
Let Assumption~\ref{assum:var-bg-distance} hold true. Let \eqref{crit:D1} and \eqref{crit:D2} be satisfied. Let $\sigma_k = \sum_{l=1}^k\lambda_{l}$. $(x_k)_{k\in\N}$ is the sequence generated by Algorithm~\ref{Alg:inexatAlg2}.  Then the following hold:
    \begin{enumerate}
        \item[(i)] (Monotonicity) $\seq[k\in\N]{ \Phi(x_k)}$ is non-increasing.
        \item[(ii)] $\sum_{k=1}^{\infty} D_{h_k}(x_\kp,x_{k})<+\infty$.
        \item[(iii)](Convergence of the function value) Additionally, if Assumption \ref{assum:var-bg-growth} holds, for any $u\in \set{x\vert \Phi(x)\leq \Phi(x_0)}$, we obtain
        \begin{equation}
            \Phi(x_N) - \Phi(u)\leq O(\frac{1}{\sigma_N})\,.
        \end{equation}
        Furthermore, if $\sigma_k\to \infty$, then $\lim \Phi(x_k)=\inf \Phi$. 
    \end{enumerate}
\end{theorem}
\begin{proof}
(i) and (ii):
For any $u\in\dom h$, by Lemma \ref{lemma:inexact-descent-ineq},  we have 
\begin{equation}\label{ineq:inexact-phi-u-phi-x}
    \lambda_k(\Phi(x_\kp)-\Phi(u))\leq D_{h_k}(u,x_{k})-D_{h_k}(u,x_\kp) - (1-\gamma )D_{h_k}(x_\kp,x_{k})+\vert\scal{U_k E_k}{u- x_\kp}\vert\,.
\end{equation}
Using the nonnegativity of $D_{h_k}(x_\kp,x_{k})$ and \eqref{crit:D1}, letting $u=x_{k}$, we have 
\begin{equation}\label{ineq:inexact-var-brg-u-descent}
\begin{split}
    \lambda_k(\Phi(x_\kp)-\Phi(x_k))&\leq -D_{h_k}(x_k,x_\kp)- (1-\gamma )D_{h_k}(x_\kp,x_{k})+\vert\scal{U_k E_k}{x_k- x_{k+1}}\vert\\
    &\leq -(1-\frac{c}{2})D_{h_k}(x_k,x_\kp)- (1-\gamma )D_{h_k}(x_\kp,x_{k})\,,\quad\text{where $c\in(0,1)$.}\\
\end{split}
\end{equation}
We derive from \eqref{ineq:inexact-var-brg-u-descent} with $c< 1$ and $\gamma\in(0,1)$ that:
\begin{gather}\label{ineq:inexact-phi-leq-0}
     \lambda_k(\Phi(x_\kp)-\Phi(x_{k}))\leq -\frac{1}{2} D_{h_k}(x_{k},x_\kp)\leq 0\,.\\
     \lambda_k(\Phi(x_\kp)-\Phi(x_{k}))\leq -(1-\gamma) D_{h_k}(x_{k+1},x_k)\leq 0\,.
\end{gather}
Since the backtracking starts at $\bar \lambda>0$, we have $0<\lambda_k\leq\bar\lambda$ for any $k\in\N$. Therefore, 
\eqref{ineq:inexact-phi-leq-0} implies that $\sum_{k=1}^{\infty}D_{h_k}(x_{k},x_\kp)\leq 2\bar \lambda\left(\Phi(x_0)-\inf_{x\in\dom h} \Phi\right)<+\infty$.
(iii):
Since $\sigma_k=\lambda_k + \sigma_{k-1}$, \eqref{ineq:inexact-phi-leq-0} implies that
\begin{equation}\label{ineq:inexact-sum-phi-x}
    \sigma_k\Phi(x_\kp) -\sigma_{k-1}\Phi(x_{k}) - \lambda_k \Phi(x_\kp)\leq 0\,.
\end{equation}
Here, we set $\sigma_0=0$.
The sublevel set $\set{x\in\mathcal{C}\vert \Phi(x)\leq \Phi(x_0)}$ is bounded due to the coercivity of $\Phi+i_\mathcal{C}$.
\eqref{ineq:inexact-phi-leq-0} implies that $\seq[k\in\N]{x_k}$ is bounded since the sublevel set $\set{x\vert \Phi(x)\leq \Phi(x_0)}$ is bounded. For any $u\in \set{x\vert \Phi(x)\leq \Phi(x_0)}$, there exists a constant $R>0$ s.t. $\norm[]{u-x_k}\leq R$.
By summing the above inequalities from $k=1$ to $N$, we obtain
\begin{equation}\label{ineq:inexact-sum-phi}
    \sigma_N \Phi(x_{N+1}) - \sum_{k=1}^{N}\lambda_k\Phi(x_\kp)\leq 0\,.
\end{equation}
Summing up \eqref{ineq:inexact-phi-u-phi-x}, using \eqref{crit:D2} and Assumption \ref{assum:var-bg-growth}, we obtain that for any $u\in\set{x\vert \Phi(x)\leq \Phi(x_0)}$,
\begin{equation}\label{ineq:inexact-sum-phi-u}
\begin{split}
    \sum_{k=1}^N \lambda_k \Phi(x_\kp)-\sigma_N\Phi(u)&\leq D_{h_1}(u,x_1) -D_{h_N}(u,x_{N+1})+\sum_{k=2}^{N}\big(D_{h_{k}}(u,x_k) - D_{h_\km}(u,x_k)\big)\\&+\sum_{k=1}^N\vert\scal{U_k E_k}{u- x_{k+1}}\vert\\
    &\leq D_{h_1}(u,x_1) -D_{h_{N}}(u,x_{N+1})+\sum_{k=2}^{N}\eta_\km D_{h_\km}(u,x_k)\\&+ \sum_{k=2}^{N}\frac{\epsilon_\km}{2} \norm[]{u-x_k}^2+\sum_{k=1}^N\norm[]{U_k E_k}\norm[]{{u- x_{k+1}}}\\
    &\leq D_{h_1}(u,x_1) -D_{h_N}(u,x_{N+1})+\sum_{k=2}^{N}\eta_{k-1} D_{h_{k-1}}(u,x_k)+ \sum_{k=1}^{\infty}\epsilon_k R^2\\& + R\sum_{k=1}^\infty D_{h_\km}(x_{k-1},x_k)\,.
\end{split}
\end{equation}
We now distinguish two cases. First, suppose that $u$ is selected s.t. $\Phi(x_N)\geq \Phi(u)$. Due to the fact that $\Phi(x_k)$ is decreasing, we have $\Phi(x_k)\geq \Phi(u)$ for any $k\leq N$. \eqref{ineq:inexact-phi-u-phi-x} together with the Assumption \ref{assum:var-bg-growth} and \eqref{crit:D2} implies that for any $k\leq N$,
\begin{equation}\label{ineq:Dh-bounded}
\begin{split}
     D_{h_{k}}(u,x_{k+1})&\leq D_{h_\km}(u,x_{k}) + \underbrace{\lambda_k(\Phi(u)-\Phi(x_k))}_{\leq 0}+RD_{h_\km}(x_{k-1},x_k)\\
     &\leq (1+\eta_{k-1}) D_{h_{k-1}}(u,x_{k})+ \epsilon_k\norm[]{u-x_{k}}^2+RD_{h_\km}(x_{k-1},x_k)\\
    &\leq (1+\eta_{k-1}) D_{h_{k-1}}(u,x_{k})+ \epsilon_kR^2+RD_{h_\km}(x_{k-1},x_k)\\
\end{split}
\end{equation}
Due to \eqref{ineq:Dh-bounded} and $\set{D_{h_k}(x_{k},x_\kp)}_{k\in\N}$, $\seq[k\in\N]{\epsilon_k}, \seq[k\in\N]{\eta_k}\in\ell_+^1(\N)$, we have $D_{h_{k}}(u,x_{k})$ is bounded by some constant $\Theta_u$.
Summing \eqref{ineq:inexact-sum-phi}, \eqref{ineq:inexact-sum-phi-u} and \eqref{ineq:Dh-bounded}, by the fact $\seq[k\in\N]{\eta_k}\in\ell_+^1$, we obtain that
\begin{equation}
    \Phi(x_{N+1})- \Phi(u) \leq \frac{D_{h_1}(u,x_1)+ \sum_{k=1}^{\infty} RD_{h_k}(x_{k},x_\kp)+\Theta_u\sum_{k=1}^{\infty}\eta_k+ R^2\sum_{k=1}^{\infty}\epsilon_k }{\sigma_N}\,.
\end{equation}
In the case $\Phi(x_{N+1})<\Phi(u)$, we still have 
\begin{equation}
    \Phi(x_{N+1})- \Phi(u)<0 \leq O(\frac{1}{\sigma_N})\,.
\end{equation}
In conclusion, for any $u\in\set{x\vert\phi(x)\leq \Phi(x_0)}$, we have 
\begin{equation}
    \Phi(x_{N+1})- \Phi(u)\leq O(\frac{1}{\sigma_N})\,
\end{equation}
According to Assumption~\ref{assum:var-bg-distance} and Lemma~\ref{lemma:sigmatoinf}, we have $\sigma_N\to\infty$ as $N\to\infty$. 
Let $N\to \infty$, for arbitrary $u\in \set{x\vert \Phi(x)\leq \Phi(x_0)}$, we have: $\lim_{N\to\infty}\Phi(x_{N})\leq \Phi(u)$ which implies that $ \lim_{N\to\infty}\Phi(x_N) =\inf_{u\in\dom h} \Phi(u)$. 
\end{proof}
Since Assumption \ref{assum:var-bg-growth} is hard to check,  we can propose a more tractable assumption to replace Assumption \ref{assum:var-bg-growth}, at the cost that the convergence rate under the new assumption achieves $O(\frac{1}{\sqrt{N}})$ theoretically. However, in practice, the performance can be much faster. 
\begin{assum}\label{assum:var-bg-mild}
    \begin{enumerate}
        \item[(1)] The sequence of reference functions $h_k$ (namely, $h_k=h+s\tilde \rho_k$) has the property that on any bounded subset of $ \dom h \times \sint \dom h$, for any sequence $(y_k)_{k\in\N}\in\sint\dom h$ and any sequence $(x_k)_{k\in\N}\subset\dom h$, if $\sum_{k=1}^\infty D_{h_k}(x_k,y_k)<+\infty$, then $ \sum_{k=1}^{\infty} \norm[]{x_k-y_k}^2<+\infty$.
        \item[(2)] There exists a constant $M$ such that for every $k\in\N$, $s\tilde \rho_k\coloneqq h_k-h$ has $M$ Lipschitz gradient.
    \end{enumerate}
\end{assum}
\begin{remark}
    Assumptions \ref{assum:var-bg-mild} is easy to satisfy.  For example, in $\R^n$,  we can assume that on any bounded subset of $\dom h$, there exists a constant $\gamma>0$ s.t for any $k\in N$, we have $h_k\succeq \gamma\norm[]{\cdot}^2$ and the differential $\nabla\tilde\rho_k$ is Lipschitz, 
    i.e. $\exists M$ s.t. for any given $k\in\N$, for any $x,y\in X$, $$\norm[*]{\nabla\tilde\rho_k(x)-\nabla \tilde\rho_k(y)}\leq M\norm[]{x-y}\,.$$
\end{remark}
In the following lemma, we provide conditions under which $h_k$ defined in \eqref{def:hk} meets Assumption~\ref{assum:var-bg-mild}. 
\begin{lemma}
    Let $\R^n$ be a space and let $P\in\R$. 
    \begin{enumerate}
        \item[(i)] Case $\mathrm{s} = 1$: take $\gamma_k=\frac{\kappa P}{\norm[]{\hat u_k}^2}$ and $\kappa>0$. Then $h_k$ satisfies Assumption~\ref{assum:var-bg-mild}.
        \item[(ii)] Case $\mathrm{s}=-1$: take $\gamma_k=\frac{\kappa P}{\norm[]{\hat u_k}^2}$, where $\kappa \in (0,1)$.  Then $h_k$ satisfies Assumption~\ref{assum:var-bg-mild}.
    \end{enumerate}
\end{lemma}

\begin{theorem}[Convergence of the function value]\label{thm:inexact-mild} Let Assumption \ref{assum:var-bg-distance} hold true and additionally assume that there exists $\alpha>0$ such that  $\alpha_k\geq \alpha$ in Assumption~\ref{assum:var-bg-distance}.  Let Assumption \ref{assum:var-bg-mild} hold true.  Let $\sigma_k = \sum_{l=1}^k\lambda_{l}$. $\seq[k\in\N]{x_k}$ is a sequence generated by Algorithm \ref{Alg:inexatAlg2} with \eqref{crit:D1} and \eqref{crit:D2} being satisfied. Then the following hold:
    \begin{enumerate}
        \item[(i)] (Monotonicity) $\seq[k\in\N]{ \Phi(x_k)}$ is non-increasing.
        \item[(ii)] $\sum_{k=1}^{\infty} D_{h_k}(x_\kp,x_{k})<+\infty$.
        \item[(iii)] (Convergence of the function value) If $\sigma_k\to \infty$, then $\lim \Phi(x_k)=\inf \Phi$.
        \item[(iv)] For any $u\in \dom h$, we obtain
        \begin{equation}
            \Phi(x_N) - \Phi(u)\leq O(\frac{1}{\sqrt{N}})\,.
        \end{equation}
    \end{enumerate}
\end{theorem}
\begin{proof}
The arguments for (i) and (ii) remain the same as those for Theorem \ref{thm:conv_under_growth_control}. Thus, $\seq[k\in\N]{x_k}$ generated by Algorithm \ref{Alg:inexatAlg2} is bounded. Furthermore, $\norm[]{u-x_k}$ is bounded for any $k\in\N$ and any $u\in\set{x\vert\phi(x)\leq \phi(x_0)}$ by some $R>0$ due to the coerciveness of $\phi$.

(iii) and (iv): Lemma \ref{lemma:inexact-descent-ineq} says that
    \begin{equation}\label{eq:descent1}
    \begin{split}
         \lambda_k(\Phi(x_\kp)-\Phi(u))&\leq D_h(u,x_{k}) -D_{h}(u,x_\kp) -D_{h}(x_\kp,x_{k})+\gamma D_{h_k}(x_{k+1},x_k)\\& + \vert \scal{\nabla\tilde\rho_k(x_{k})-\nabla\tilde\rho_k(x_\kp)}{u-x_\kp}\vert+ \vert\scal{U_k E_k}{u- x_{k+1}}\vert\\
         &\leq D_h(u,x_{k}) -D_{h}(u,x_\kp) -D_{h}(x_\kp,x_{k})+\gamma D_{h_k}(x_{k+1},x_k)  \\
         & + \vert \scal{\nabla\tilde\rho_k(x_{k})-\nabla\tilde\rho_k(x_\kp)}{u-x_\kp}\vert+ \norm[]{U_k E_k}\norm[]{u- x_{k+1}}\\
    \end{split}
    \end{equation}
    where $\gamma<1$. Summing up \eqref{eq:descent1}, we obtain
    \begin{multline}\label{ineq:sum-phi-rhok}
         \sum_{k=1}^N \lambda_k\Phi(x_k)-\sigma_N\Phi(u)\leq D_h(u,x_{k-1}) + \sum_{k=1}^N\vert \scal{\nabla\tilde\rho_k(x_{k})-\nabla\tilde\rho_k(x_\kp)}{u-x_\kp}\vert \\+\sum_{k=1}^N D_{h_k}(x_\kp,x_{k})
          \quad + \sum_{i=1}^N\norm[]{U_k E_k}\norm[]{u- x_{k+1}}\,.
    \end{multline}
    Summing \eqref{ineq:inexact-sum-phi} and \eqref{ineq:sum-phi-rhok}, by \eqref{crit:D2}, we obtain
    \begin{equation}\label{ineq:phi-var-cs}
    \begin{split}
        \Phi(x_{N+1}) - \Phi(u)&\leq \frac{D_{h}(u,x_1)}{\sigma_N} + \frac{ \sum_{k=1}^N\vert \scal{\nabla\tilde\rho_k(x_{k})-\nabla\tilde\rho_k(x_\kp)}{u-x_\kp}\vert}{\sigma_N } \\&+\frac{\sum_{k=1}^N D_{h_k}(x_\kp,x_{k})}{\sigma_N}
          + \frac{\sum_{i=1}^N\norm[]{U_k E_k}\norm[]{u- x_{k+1}}}{\sigma_N}\\
        & \leq \frac{D_{h}(u,x_1)}{\sigma_N} + \frac{1}{ \sigma_N} \sum_{k=1}^N \norm[*]{\nabla\tilde\rho_k(x_{k})-\nabla\tilde\rho_k(x_\kp)}\norm[]{u-x_\kp}\\&+\frac{\sum_{k=1}^N D_{h_k}(x_\kp,x_{k})}{\sigma_N}   + \frac{\sum_{i=1}^N\norm[]{U_k E_k}\norm[]{u- x_{k+1}}}{\sigma_N}\\
        & \leq \frac{D_{h}(u,x_1)}{\sigma_N} + \frac{1}{ \sigma_N^{1/4}} \sum_{k=1}^N \norm[*]{\nabla\tilde\rho_k(x_{k})-\nabla\tilde\rho_k(x_\kp)}\frac{\norm[]{u-x_\kp}}{\sigma_N^{3/4}}\\& +\frac{\sum_{k=1}^N D_{h_k}(x_\kp,x_{k})}{\sigma_N}  + \frac{\sum_{i=1}^N\norm[]{U_k E_k}\norm[]{u- x_{k+1}}}{\sigma_N}\\
        (\text{H\"older inequality})& \leq \frac{D_{h}(u,x_1)}{\sigma_N} + \frac{1}{ \sigma_N^{1/4}} \big (\sum_{k=1}^N \norm[*]{\nabla\tilde\rho_k(x_{k})-\nabla\tilde\rho_k(x_\kp)}^2\big )^{1/2}\big (\sum_{k=1}^{N}\frac{\norm[]{u-x_\kp}^2}{\sigma_N^{3/2}}\big)^{1/2}\\&+ \frac{\sum_{k=1}^N D_{h_k}(x_\kp,x_{k})}{\sigma_N} + \frac{\sum_{i=1}^N\norm[]{U_k E_k}\norm[]{u- x_{k+1}}}{\sigma_N}\\
        (\text{\eqref{crit:D2}})& \leq \frac{D_{h}(u,x_1)}{\sigma_N} + \frac{1}{ \sigma_N^{1/4}} \big (\sum_{k=1}^N \norm[*]{\nabla\tilde\rho_k(x_{k})-\nabla\tilde\rho_k(x_\kp)}^2\big )^{1/2}\big(\frac{NR^2}{\sigma_N^{3/2}}\big)^{1/2} \\
         & + \frac{\sum_{k=1}^N D_{h_k}(x_\kp,x_{k})}{\sigma_N} + \frac{\sum_{i=1}^N D_{k-1}(x_{k-1},x_k)R}{\sigma_N}\\
        & \leq \frac{D_h(u,x_0)}{\sigma_N} + \frac{1}{ \sigma_N^{1/4}} \big (\sum_{k=1}^N \norm[*]{\nabla\tilde\rho_k(x_{k})-\nabla\tilde\rho_k(x_\kp)}^2\big )^{1/2}\big(\frac{N}{\sigma_N^{3/2}}\big)^{1/2}R \\&\quad+ \frac{(1+R)\sum_{k=0}^N D_{h_k}(x_\kp,x_{k})}{\sigma_N}\\
    \end{split}
    \end{equation}
    Since, for any $k$, $\alpha_k\geq \alpha>0$, there exists $\underline\lambda>0$ such that, for each $k$, $\lambda_k\geq \underline \lambda$.
    We simplify equation \eqref{ineq:phi-var-cs} to obtain:
    \begin{multline}
            \Phi(x_{N+1}) - \Phi(u)\leq \frac{D_{h}(u,x_1)}{N\underline \lambda} + \frac{1}{ (\underline \lambda N)^{1/2}} \big (\sum_{k=1}^N \norm[*]{\nabla\tilde\rho_k(x_{k-1})-\nabla\tilde\rho_k(x_k)}^2\big )^{1/2}\big(\frac{1}{\underline \lambda^{3/4}}\big)R\\
            + \frac{\sum_{k=1}^N D_{h_k}(x_\kp,x_{k})}{N\underline\lambda}
    \end{multline}
    By Assumption \ref{assum:var-bg-mild}, $\alpha_k\geq\alpha>0$ for $k=1,\cdots$ and the fact that $$\sum_{k=1}^{\infty}D_{h_k}(x_k,x_{k-1})<+\infty\,,$$ we have $\sum_{k=1}^\infty D_{h}(x_{k-1},x_k)$ and $\sum_{k=1}^{\infty}\norm[]{x_k-x_{k-1}}^2<+\infty$. By Assumption \ref{assum:var-bg-mild} that $\nabla\tilde\rho_k$ is $M$-Lipschitz, we obtain $\sum_{k=1}^{\infty}\norm[*]{\nabla \tilde\rho_k(x_k)-\nabla \tilde\rho_k(x_{k-1})}^2\leq M \sum_{k=1}^{\infty}\norm[]{x_k-x_{k-1}}^2<+\infty$.
    In conclusion, we have $\Phi(x_N) - \Phi(u)\leq O(\frac{1}{\sqrt{N}})$.
    
\end{proof}
So far, we have Theorems~\ref{thm:conv_under_growth_control} and ~\ref{thm:inexact-mild} to guarantee convergence of Algorithm~\ref{Alg:inexatAlg2} in function values, i.e., $\Phi(x_k)\to\inf \Phi$ as $k\to\infty$. 
For variable Bregman divergence, we can easily obtain sequential  convergence based on convergence of $\Phi(x_k)$.
\begin{theorem}[Subsequential convergence of iterates]\label{thm:var-bregman-seq-conv}
Let $(x_k)_{k\in\N}$ be a sequence generated by Algorithm~\ref{Alg:inexatAlg2} and $\seq[k\in\N]{\Phi(x_k)}$ be a sequence converging to the optimal value. Then any limit point of $\seq[k\in\N]{x_k}$ is a solution to \eqref{problem2}. Furthermore, if additionally we assume \eqref{problem2} has a unique solution, then the sequence $\seq[k\in\N]{x_k}$ converges to this solution.
\end{theorem}
\begin{proof}
This proof is  from \cite[Theorem 2]{bauschke2017descent}.
\end{proof}
By utilizing \cite[Theorem 4.1]{van2016variable}, we can also obtain a global  convergence of iterates.
\begin{theorem}[Global  convergence of iterates]\label{thm:var-bregman-seq-conv2}
Let $(x_k)_{k\in\N}$ be a sequence generated by Algorithm~\ref{Alg:inexatAlg2} where $h_k$ is generated by \eqref{def:hk} with $h_0(x)$. Let Assumption~\ref{assum:var-bg-growth} hold with $\epsilon_k\equiv 0$ for any $k\in\N$.   Suppose that, for every $x\in\sint \dom h_0$, $D_{h_0}(x,\cdot)$ is coercive, $\argmin_{\mathcal{C}}\Phi\cap \sint\dom h_0\neq\emptyset$ and the following holds:
\begin{enumerate}
    \item Either $\argmin_{x\in \mathcal{C}} \Phi(x)\subset\sint\dom h_0$ or $\dom h_0^*$ is open and $\nabla h_0^*$ is  continuous.
    \item There exists $h_{\mathrm{ref}}\in\mathcal{F}(h_0)$ such that for every $k\in\N$, $h_{\mathrm{ref}}\succeq h_k$. 
\end{enumerate}
Then there exists $\bar x\in\argmin_{x\in\mathcal{C}}\Phi$ such that $x_k\to\bar x$ as $k\to\infty$.
\end{theorem}
\begin{proof}
    We can directly utilize \cite[Theorem 4.1]{van2016variable}. It is sufficient to show that the sequence $(x_k)_{k\in\N}$ generated by Algorithm~\ref{Alg:inexatAlg2} is quasi-Bregman monotone (\cite[Definition 2.4]{van2016variable}). That is verified by \eqref{ineq:Dh-bounded}.
\end{proof}

\subsubsection{Experiment}
In this section, we consider a Poisson linear inverse problem \cite{bauschke2017descent,vardi1985statistical}. Let $b\in\R^m_{++}$, and $a_i\in\R^n_+$ denote the rows of the matrix $A$. Assume $a_i\neq 0$ for any $i\in\set{1,2,\ldots, m}$, and $r_j\coloneqq\sum_{i=1}^m a_{ij}>0$ for all $j$. Thus, for any $x\in\R^{n}_{++}$, we have $\scal{a_i}{x}>0$ for all $i=1,\cdots,m$.

Then, the problem is written as 
\begin{equation}\label{problem:PoissonLinearProblem}\tag{P}
\min_{x\in\R^n_+} f(x)+g(x)\,,
\end{equation}
where $f(x)\coloneqq\sum_{i=1}^m\{\scal{a_i}{x}-b_i\log\scal{a_i}{x}\}$ and $g(x)\coloneqq \norm[1]{x}$. We set $h_0(x)=-\sum_{j=1}^n\log x_j$. Then, $f$ is $L$ relatively smooth w.r.t $h_0$ where $L=\sum_{i=1}^m b_i$ (see \cite{bauschke2017descent}).  \cite{bauschke2017descent} proposed BPG (Bregman proximal gradient method) with Bregman divergence generated by $h_0$. Their algorithm has a fixed stepsize $\lambda=1/L$. However, $\lambda$ can be very small in practice.  We employ our algorithm with variable Bregman divergence based on a backtracking line search strategy to guarantee convergence. The Bregman divergence is generated by $ h_k$ where $ h_k(x)=h_0(x)+\frac{1}{2}\norm[P+\mathrm{s}Q_k]{x}^2$ with $\mathrm{s}\in\set{1,-1}$ and $Q_k=U_kU_k^\top$ generated by 0SR1 method. We denote $h_0(x)+\frac{1}{2}\norm[P]{x}^2$ by $h$. Then, the corresponding root-finding problem is given by 
\begin{equation}
    \ell(\beta)\coloneqq - U_k^\top\partial (\lambda_k g+h)^{*}(\nabla h(x_k) - \lambda_k\nabla f(x_k) -\mathrm{s} U_k\beta)  +\beta+U_k^\top x_k =0\,.
\end{equation}
Besides, we also apply our algorithm with $ h_k\equiv h$, which reduces to a Bregman proximal gradient method based on backtracking linesearch. By comparing those algorithms, we show that our algorithm is the fastest in this experiment and the variable Bregman divergence works. In this experiment, we set $m=5000$ and $n=1500$. The optimal value $\inf_{x\in\R^n} f+g$ is estimated using $10^5$ times Bregman proximal gradient method with backtracking (BPG\_bt). 
\begin{figure}[h]
\centering
\includegraphics[width=7 cm]{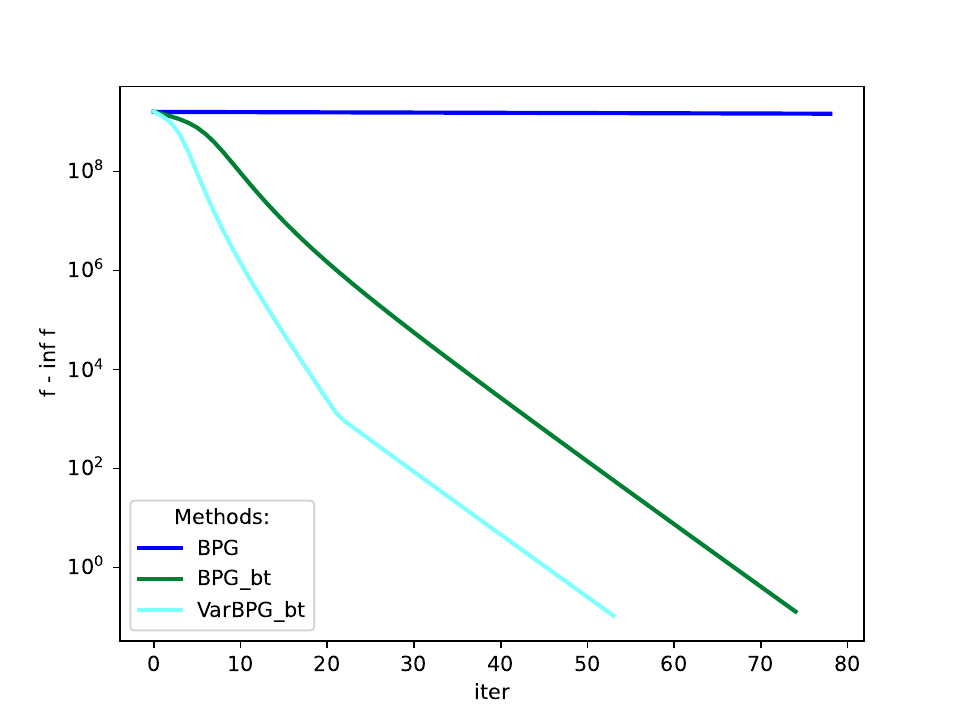}
\includegraphics[width=7 cm]{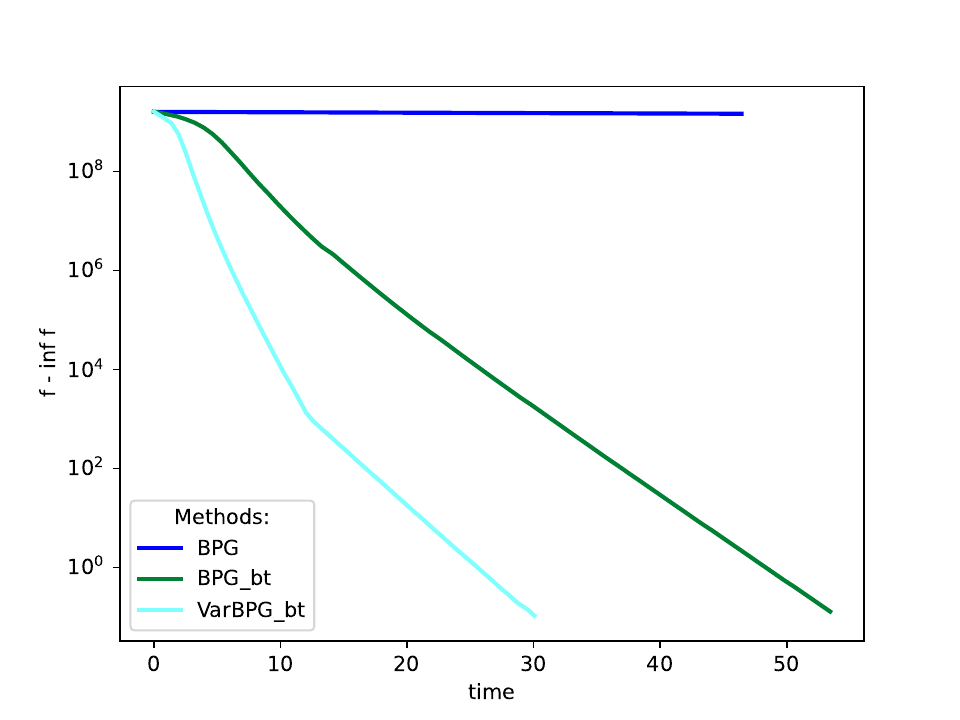}
\caption{The figures show that the convergence plot of Algorithms against the number of iterations and time,  respectively. BPG refers to Bregman proximal gradient method with a fixed stepsize. BPG\_bt refers to BPG with backtracking line search. And VarBPG\_bt refers to BPG with variable Bregman divergence and Backtracking linesearch.}
\label{fig:varBregman}
\end{figure}
\section{Conclusion}
In this paper, we proposed a Bregman proximal calculus which enables us to evaluate proximal mapping w.r.t Bregman divergence with low-rank perturbation efficiently. Based on the Bregman proximal calculus, we proposed two algorithms: Algorithm~\ref{Alg:inexatAlg1} aiming at solving a linearly constrained problem and the other aimed at combining quasi-Newton method with Bregman divergence to achieve faster convergence. For both algorithms, we incorporated errors from inexact Bregman proximal mapping and gave several tracctable criteria to guarantee convergence. However, developing a fixed stepsize strategy or an easier line search Algorithm~\ref{Alg:inexatAlg2} remains a direction in the future. 
\section*{Acknowledgment}
This work was supported by Deutsche Forschungsgemeinschaft (Grant numbers OC150/3-1) and Agence Nationale de la Recherche (Grant numbers ANR-20-CE92-0037-01).


\appendix

\bibliographystyle{plain} 
\bibliography{ref} 

\end{document}